\documentclass[11pt]{article}
\usepackage[T1]{fontenc}
\usepackage[utf8]{inputenc}
\usepackage{amsmath,amssymb,amsthm}
\usepackage{geometry}
\usepackage[expansion=false]{microtype}
\usepackage{enumitem,booktabs,longtable,array}
\usepackage[table]{xcolor}
\usepackage[hidelinks]{hyperref}
\usepackage{cleveref}
\newcommand{\Prob}{\mathbb P}
\newcommand{\E}{\mathbb E}
\newcommand{\N}{\mathbb N}
\newcommand{\GWT}{\mathbb T}
\newcommand{\M}{\widehat M}
\newcommand{\empirical}{\widehat M}
\newcommand{\Mi}{\widehat{\mathcal M}}

\newcommand*{\BRW}{\textsf{BRW}}
\newcommand{\renyi}[1]{\mathsf{h}_{#1}}

\newtheorem{theorem}{Theorem}[section]
\newtheorem{lemma}[theorem]{Lemma}
\newtheorem{prop}[theorem]{Proposition}

\theoremstyle{remark}

\usepackage{tocloft}
\title{Asymptotic R\'enyi entropies of branching random walks on groups}
\author{Nadia Fellin, Martin Kl\"otzer, and Ecaterina Sava-Huss}
\date{\today}
\begin{document}
\maketitle

\begin{abstract}
We study the asymptotic Rényi entropies of the empirical distributions of supercritical branching random walks (BRW) on infinite countable groups $G$. We provide a complete description for every  $\alpha\in[0,\infty]$, including the Shannon entropy at $\alpha=1$, thereby extending the results of \cite{brieussel2026phasetransitionasymptoticentropy}. For $\alpha>1$, we establish a phase transition analogous to that of the Shannon entropy, with critical value $\renyi{\alpha}$, the asymptotic Rényi entropy of order $\alpha$ of the underlying random walk on $G$ (see \cite{golubeva2024asymptotic} for its definition and existence). For $\alpha<1$, we show that the phase transition changes qualitatively through the emergence of an intermediate regime.
\end{abstract}

\begingroup
\small
\setlength{\baselineskip}{13pt}
\tableofcontents
\endgroup

\section{Introduction}\label{sec:intro}

Let $G$ be an infinite countable group, let $\pi$ be an offspring distribution
with finite mean $\rho>1$, and let $\mu$ be a probability measure on $G$.
We consider the branching random walk $\operatorname{BRW}(G,\pi,\mu)$,
a particle system in which branching and spatial motion evolve simultaneously
in discrete time. Starting from a single particle at the identity
of $G$, the process evolves as follows. Each particle independently produces
a random number of offspring according to $\pi$ and is then replaced by
its offspring. Each offspring independently moves from its parent's location
by a random increment with law $\mu$. Let $Z_n$ denote the total number of particles in generation $n$, and write
$M_n(x):=\#\{\text{particles in generation }n\text{ at }x\}$ for $x\in G$,
for the corresponding particle counts. The process $(Z_n)_{n\geq 0}$ is a
supercritical Galton--Watson process with $\mathbb{E}[Z_n]=\rho^n$.
On the event $\{Z_n>0\}$, the empirical distribution of the $n$-th generation
is the probability measure $\overline M_n$ on $G$ defined by
\[
\overline M_n(x):=\frac{M_n(x)}{Z_n},
\qquad x\in G.
\]
We also consider the measure $\empirical_n$ obtained by normalizing the
particle counts by $\rho^n$, namely $\empirical_n(x):=
M_n(x)/\rho^{n}$, for $x\in G$.
A supercritical branching random walk spreads through space as its population grows. One way to describe the spread of the population is by studying the spatial profile of a generation after rescaling. This theory goes back to Stam \cite{StamCLT}, who proved a central limit theorem for the rescaled empirical distribution on $\mathbb Z$, answering a conjecture of Harris. Biggins \cite{CLTBiggins} extended this theory, obtaining stable-law limits and local limit theorems. For branching random walks on transitive graphs, Kaiser, Klötzer, and
Sava-Huss \cite{CLTSavaHuss} established a law of large numbers for the mean
displacement of the population. Under suitable assumptions on the underlying
random walk, they also proved a Stam-type central limit theorem for the
empirical displacement distribution. These results characterize the
asymptotic rate of displacement of the population and the fluctuations of
its spatial profile around the corresponding typical displacement.

The spatial extent of a branching random walk can also be studied through
its extremal particles. The maximal and minimal displacements measure the
distances from the starting point to the farthest and nearest particles,
respectively. On $\mathbb{R}$, the classical results of Hammersley
\cite{MaxDisHammersley}, Kingman \cite{MaxDisKingman}, and Biggins
\cite{MaxDisBiggins} show that, under suitable hypotheses, the position of
the rightmost particle grows at an asymptotically linear rate on the
survival event. Kaiser, Klötzer, Kolesko, and Sava-Huss
\cite{MaxDisSavaHuss} extended these results to free products of finite
groups. On $\mathbb{R}$, Addario-Berry and Reed \cite{MaxDisAddario} refined the
first-order asymptotics by identifying a correction of order $\log n$
and proving tightness of the centered maximum. Aïdékon
\cite{MaxDisAidekon} subsequently established convergence in distribution
in the nonlattice boundary case under suitable moment assumptions.
Although the extremal displacements provide information about the spatial
behavior of the population, they don't reveal much about its distribution within
that range. Two generations with identical minimal and maximal displacements may
exhibit different spatial profiles, with the population
concentrated at a few sites in one generation and distributed relatively
evenly across many sites in the other.

The distinction between weak and strong survival provides another perspective
on the spatial behavior of a branching random walk. In the weak survival
regime, the population survives globally with positive probability while
visiting each finite set only finitely often almost surely. In the strong
survival regime, the starting point is visited infinitely often with positive
probability. Under the usual irreducibility assumptions, the threshold
separating these regimes is given by $\rho=1/\mathsf{r}$,  where $\mathsf{r}$ is the spectral radius of the
underlying random walk $(G,\mu)$. The escape behavior is closely related to the limit set of the branching
random walk, defined as the set of boundary accumulation points of sites visited by the process. On homogeneous trees, Hueter and Lalley \cite{BoundDimHueter} determined the Hausdorff dimension
of the limit set up to and including the critical value. For branching random walks on non-elementary hyperbolic
groups, Sidoravicius, Wang, and Xiang \cite{BoundDimSid} showed that, in
the same regime, the Hausdorff dimension of the limit set is at most half
that of the ambient boundary, with respect to a visual metric.

The limit set describes the boundary directions in which particles accumulate. To quantify how the population is distributed among these
directions, one may study the limiting behavior of the empirical
distributions. Candellero and Hutchcroft \cite{BoundCandHutch} proved the
almost sure weak convergence of rescaled population measures to a random
measure on the Martin boundary. In a more general framework for branching Markov
chains, Kaimanovich and Woess \cite{BoundWoess} established the almost sure
weak convergence of empirical distributions to random probability measures
on the boundary, and for hyperbolic branching Brownian motion this has been recently investigated in \cite{Woess2027, geldbach2026hyperbolicbranchingbrownianmotion}. These limiting measures quantify the relative mass of the
population escaping toward different regions of the boundary.

A natural question concerning the spatial profile of a branching random walk
is how diverse the locations of the particles in a given generation are.
Brieussel, Kaiser, Klötzer, and Sava-Huss \cite{brieussel2026phasetransitionasymptoticentropy} addressed this question through the Shannon entropy of the empirical distribution. Conditionally on
the realized population, this entropy measures the uncertainty in the
location of a particle chosen uniformly from generation $n$.
The asymptotic behavior of this entropy is governed by two competing rates.
The population grows at exponential rate $\log\rho$ on survival, whereas
the distribution of the underlying random walk after $n$ steps is typically
spread over approximately $e^{n\renyi{1}(\mu)}$ sites on the exponential
scale, where $\renyi{1}(\mu)$ denotes the asymptotic entropy of the
random walk $(G,\mu)$. If $\log\rho<\renyi{1}(\mu)$, the growth of the asymptotic entropy of the empirical distribution of the branching random walk is limited by the population size, and if $\log\rho>\renyi{1}(\mu)$, it is limited
by the spatial spread of the underlying walk $(G,\mu)$. More precisely, under the hypotheses of
\cite[Theorem 1]{brieussel2026phasetransitionasymptoticentropy}, the Shannon entropy of
the empirical distribution, divided by $n$, converges almost surely to $\min\{\log\rho,\renyi{1}(\mu)\}$. This yields a phase transition at $\log\rho=\renyi{1}(\mu)$. For the importance of the entropy in the asymptotic behavior of  the random walk $(G,\mu)$, we refer the reader to the introduction of \cite{brieussel2026phasetransitionasymptoticentropy}.

In this paper, we investigate how the preceding phase transition for the asymptotic entropy of the empirical distribution of branching random walks extends
to asymptotic Rényi entropies as first introduced in \cite{PaperRenyi}. In \cite{golubeva2024asymptotic}, these Rényi entropies were investigated as a family of invariants for random walks on groups. The Rényi entropy
of order $\alpha>0$, $\alpha\neq 1$, of a probability distribution $\nu$ on $G$ is defined in \cite{golubeva2024asymptotic} as
\[
H_\alpha(\nu)=\frac{1}{1-\alpha}\log\sum_{x\in G}\nu(x)^\alpha.
\]
The remaining orders are defined by taking limits. For $\alpha=0$,
$H_0(\nu)$ is the logarithm of the cardinality of the support of $\nu$;
for $\alpha=1$, $H_1(\nu)$ coincides with the Shannon entropy; for $\alpha=\infty$, $H_\infty(\nu)=-\log\sup_{x\in G}\nu(x)$.
The parameter $\alpha$ controls how sensitive the entropy is to the
distribution of mass among sites. Orders of $\alpha$ below one are relatively more
sensitive to sites carrying small amounts of particles, whereas orders of $\alpha$ above
one put more weight to sites carrying a large fraction of the population. For instance, the
Rényi entropy of order  $\alpha=2$ of the empirical distribution of the branching random walk is the negative logarithm of the probability that two particles sampled independently and
uniformly from the same generation occupy the same site.

Let $\mu^{(n)}$ denote the $n$-step distribution of the underlying random
walk $(G,\mu)$, and write $\renyi{\alpha}(\mu)=
\lim_{n\to\infty}H_\alpha(\mu^{(n)})/n$ for its asymptotic Rényi entropy of order $\alpha$.
For $\alpha>1$, we generalize \cite[Theorem 1]{brieussel2026phasetransitionasymptoticentropy} 
to Rényi entropies of order $\alpha$, and we show that the asymptotic Rényi entropy of order $\alpha$ for the measures $\overline{M}_n$ and $\widehat{M}_n$ is given by $\min\{\log\rho,\renyi{\alpha}(\mu)\}$,
so that the phase transition occurs at
$\log\rho=\renyi{\alpha}(\mu)$. For $0\leq\alpha<1$, the phase structure is more intricate. In this range,
an intermediate regime can arise between the regime in which the empirical
entropy rate is limited by the population growth and that in which it
coincides with $\renyi{\alpha}(\mu)$.
To describe the intermediate regime, let $Y_n$ denote the position of
the underlying random walk $(G,\mu)$ at time $n$, and set $L_n=-\log\mu^{(n)}(Y_n)$.
Consider the limiting normalized log moment-generating function of $L_n$,
defined by
\begin{equation}\label{eq:defLambda}
\Lambda(t):=\lim_{n\to\infty}\frac{1}{n}\log\E\big[e^{tL_n}\big],
\end{equation}
for those $t\in\mathbb R$ for which the limit exists, and denote its
Fenchel--Legendre transform by $\Lambda^*$. For $0\leq\alpha<1$, set
$s_\alpha:=\Lambda'_-(1-\alpha)$, where $\Lambda'_-$ denotes the left derivative of $\Lambda$.
The asymptotic empirical entropy rate of order $\alpha\in[0,1)$ is then described by the function
$\Psi_\alpha$
\begin{equation} \label{eq:psi_limit_function}
\Psi_\alpha(\log\rho)=
\begin{cases}
\log\rho, & 0<\log\rho\le \renyi{1}(\mu),\\[3pt]
\log\rho-\dfrac{\Lambda^*(\log\rho)}{1-\alpha},
   & \renyi{1}(\mu)<\log\rho<s_\alpha,\\[6pt]
\renyi{\alpha}(\mu), & \log\rho\ge s_\alpha.
\end{cases}
\end{equation}
The three branches correspond, respectively, to the small population
regime, the intermediate regime, and the large population regime in which the empirical
entropy rate coincides with the asymptotic Rényi entropy of the underlying
walk. The intermediate regime is governed by the rate function
$\Lambda^*$. When the two thresholds coincide, the intermediate regime
is absent and the expressions at the endpoints agree.
Theorem~\ref{thm:main_branching} below provides a precise description of the
asymptotic empirical entropy rates for branching random walks. For orders
$0\leq\alpha<1$, the entropy rate coincides with $\Psi_\alpha(\log\rho)$
in both the small and large population regimes. In the intermediate
regime, the same conclusion holds provided that $\Lambda$ is
differentiable on $(0,1-\alpha)$. In the absence of differentiability,
the theorem provides bounds on the entropy rate and specifies conditions
under which equality holds. Throughout, we denote by $\xi$ a random variable with distribution $\pi$.
\begin{theorem}[$\alpha$-Rényi entropy for branching random walks]\label{thm:main_branching}
Let $G$ be a countable group and consider $\operatorname{BRW}(G,\pi,\mu)$,
where $\mu$ has finite support and $\pi(0)=0$. Let $\xi$ have distribution
$\pi$ with mean $\rho>1$. Then the following statements hold almost surely. 
\begin{enumerate}[label=\textup{(\arabic*)},ref=\arabic*]
\item\label{branching_large_alpha} \textbf{The case $\alpha\in(1,\infty]$.}
If $\alpha<\infty$ and $\mathbb{E}[\xi^\alpha]<\infty$, then
\[
\lim_{n\to\infty}\frac{H_\alpha(\overline M_n)}{n}=\lim_{n\to\infty}\frac{H_\alpha(\widehat M_n)}{n}
=\min\{\log\rho,\renyi{\alpha}(\mu)\}.
\]
If $\alpha=\infty$ and $\E[\xi^q]<\infty$ for every integer $q\geq 2$, then the same conclusion holds with $\renyi{\infty}$ instead of $\renyi{\alpha}$.

\item\label{branching_small_alpha}\textbf{The case $\alpha\in[0,1)$.}
Suppose that $\mathbb{E}[\xi^2]<\infty$, let $\Lambda$ defined as in equation \eqref{eq:defLambda} and $s_\alpha=\Lambda'_-(1-\alpha)$.
If $\Lambda$ is differentiable on $(0,1-\alpha)$, or if
$\log\rho\notin(\renyi{1}(\mu),s_\alpha)$, then
\[
\lim_{n\to\infty}\frac{H_\alpha(\overline M_n)}{n}=\lim_{n\to\infty}\frac{H_\alpha(\widehat M_n)}{n}
=\Psi_\alpha(\log\rho).
\]
In the intermediate regime
$\renyi{1}(\mu)<\log\rho<s_\alpha$, without assuming differentiability,
\[
\renyi{1}(\mu)
\leq \liminf_{n\to\infty}\frac{H_\alpha(\widehat M_n)}{n}
\leq \limsup_{n\to\infty}\frac{H_\alpha(\widehat M_n)}{n}
\leq \Psi_\alpha(\log\rho).
\]
The upper bound is attained if there exists $t_0\in(0,1-\alpha)$ such that $\log\rho\in\{\Lambda'_-(t_0),\Lambda'_+(t_0)\}$. In this case, the limit exists and equals $\Psi_\alpha(\log\rho)$.
\end{enumerate}
\end{theorem}
The same bounds and conclusions hold with $\widehat M_n$ replaced by
$\overline M_n$.
Part \eqref{branching_large_alpha} of \Cref{thm:main_branching} is proven in \Cref{sec:large_a_brw}. Part \eqref{branching_small_alpha} of \Cref{thm:main_branching}  is more involved; the case $\alpha \in (0,1)$ is proven in \Cref{sec:log-likelihood}, \Cref{sec:entropic-tubes}, and \Cref{sec:small_a_brw}, while for $\alpha=0$ the proof is done in \Cref{sec:alpha=0}.

To isolate the effect of spatial movement from the genealogical dependencies
of the branching process, we also consider independent random walks.
For $\rho>1$, let $N_n=\lfloor\rho^n\rfloor$ and let
$Y_{n,1},\ldots,Y_{n,N_n}$ denote the positions at time $n$ of
$N_n$ independent walks with step distribution $\mu$, all started at the
identity of $G$. Their empirical distribution is
\[
\widehat{\mathcal M}_n(x):=\frac{1}{N_n}\sum_{i=1}^{N_n}
\mathbf{1}_{\{Y_{n,i}=x\}}, \qquad x\in G.
\]
This theorem establishes the entropy asymptotics for $N_n$ independent random walks.
\begin{theorem}[$\alpha$-Rényi entropy for independent random walks]
\label{thm:main_independent}
Let $G$ be a countable group, let $\mu$ have finite support, and let
$\rho>1$. The following statements hold almost surely.
\begin{enumerate}[label=\textup{(\arabic*)},ref=\arabic*]
\item\label{indep_large_alpha}
\textbf{The case $\alpha\in(1,\infty]$.} Almost surely
\[
\lim_{n\to\infty}\frac{H_\alpha(\widehat{\mathcal M}_n)}{n}=\min\{\log\rho,\renyi{\alpha}(\mu)\}.
\]
\item\label{indep_small_alpha}
\textbf{The case $\alpha\in[0,1)$.}
Let $\Lambda$ be defined by \eqref{eq:defLambda} and $s_\alpha=\Lambda'_-(1-\alpha)$. If $\Lambda$ is differentiable on $(0,1-\alpha)$ or $\log\rho\notin(\renyi{1}(\mu),s_\alpha)$, then
\[
\lim_{n\to\infty}\frac{H_\alpha(\widehat{\mathcal M}_n)}{n}=\Psi_\alpha(\log\rho).
\]
In the intermediate regime $\renyi{1}(\mu)<\log\rho<s_\alpha$, without assuming differentiability,
\[
\renyi{1}(\mu)
\leq \liminf_{n\to\infty}\frac{H_\alpha(\widehat{\mathcal M}_n)}{n}
\leq \limsup_{n\to\infty}\frac{H_\alpha(\widehat{\mathcal M}_n)}{n}
\leq \Psi_\alpha(\log\rho).
\]
The upper bound is attained if there exists $t_0\in(0,1-\alpha)$ such that 
$\log\rho\in\{\Lambda'_-(t_0),\Lambda'_+(t_0)\}$.
\end{enumerate}
\end{theorem}
Part \eqref{indep_large_alpha} of \Cref{thm:main_independent} is proven in \Cref{sec:large_a_ind}. Part \eqref{indep_small_alpha} of \Cref{thm:main_independent} for $\alpha \in (0,1)$ is proven in \Cref{sec:log-likelihood} and \Cref{sec:irw-alpha-small}, while the case $\alpha=0$ is established in \Cref{sec:alpha=0}.

\textbf{Proof ideas.} 
We briefly outline the main ideas of the proofs, beginning with the
simpler case $\alpha>1$. For independent walkers, the upper
bound follows from binomial moment estimates. In the branching random walks setting,
we decompose the population into descendant subtrees. Their conditional
independence, combined with Young's convolution inequality, yields a
recursive moment bound with the same exponential growth rates, and 
the population size provides the matching lower bound in the
small population regime. In the large population regime, we obtain the
lower bound by showing that, among sufficiently many independent
descendant subtrees, at least one contributes at the required exponential
scale. Comparing the resulting rates identifies the transition at
$\log\rho=\renyi{\alpha}(\mu)$.

For $0<\alpha<1$, the entropy is more sensitive to sites with low
occupancy. The expected number of particles at a site $x\in G$ is
$\rho^n\mu^{(n)}(x)$. In the independent random walks setting, the expected contribution
of $x$ to the sum of the $\alpha$-th powers of the occupation numbers
is of order $\min\bigl\{\rho^n\mu^{(n)}(x),\rho^{n\alpha}\mu^{(n)}(x)^\alpha\bigr\}$.
The same expression provides an upper bound in the branching random walks setting.
Summing over sites reduces the problem to the large deviation behavior of $L_n=-\log\mu^{(n)}(Y_n)$, 
and exponential tilting identifies the range of endpoint probabilities that contribute at most to 
the sum. The resulting variational problem gives rise to the three
regimes described above. The key step in establishing the lower bound for branching random walks is
to extend the analysis to entire ancestral trajectories. At a
differentiability point $t$ of $\Lambda$, we construct an entropic tube
of sublinear width around the linear trajectory of slope $\Lambda'(t)$.
Under the exponentially tilted law, the walk remains within this tube
with probability tending to one. Restricting to particles whose ancestral trajectories lie in the tube
provides control over both their endpoint probabilities and the
probabilities of their ancestral positions at the generation when two
lineages diverge. Second moment estimates then show that a descendant
subtree can produce many such particles distributed over sufficiently
many sites. Applying this estimate to many conditionally independent
descendant subtrees yields the desired almost sure lower bound.
At order zero, the upper bound follows from a direct estimate of the number
of occupied sites. The lower bound follows by the monotonicity of Rényi
entropy in $\alpha$, upon letting $\alpha\downarrow 0$ in the bounds for
$\alpha>0$.

\textbf{Structure of the paper.}
In \Cref{sec:prelim}, we introduce Rényi entropies and asymptotic Rényi
entropies, Galton--Watson trees, and branching random walks, and state
the standing assumptions of the paper. The two subsections of \Cref{sec:large_alpha} establish
part~\eqref{indep_large_alpha} of \Cref{thm:main_independent} and
part~\eqref{branching_large_alpha} of \Cref{thm:main_branching}, respectively,
for $\alpha\in(1,\infty)$. The case $\alpha=\infty$ follows directly.
\Cref{sec:alpha-01} develops the tools required to prove
part~\eqref{branching_small_alpha} of \Cref{thm:main_branching} and
part~\eqref{indep_small_alpha} of \Cref{thm:main_independent}.
In \Cref{sec:log-likelihood}, we introduce the limiting log
moment-generating function $\Lambda$, its Fenchel--Legendre transform
$\Lambda^*$, the exponential change of measure, and the threshold function
$\Psi_\alpha$. The results of this subsection are used in both models.
\Cref{sec:irw-alpha-small} completes the proof for independent random walks
when $\alpha\in(0,1)$.
In \Cref{sec:entropic-tubes}, we study entropic tubes and typical particles,
which form the basis of the proof for branching random walks given in
\Cref{sec:small_a_brw}. The case $\alpha=0$ is treated jointly for both models in
\Cref{sec:alpha=0}, completing the proofs of the main theorems.
We illustrate our results through two examples in \Cref{sec:examples}
and collect auxiliary results in \Cref{sec:appendix}.
Finally, \Cref{sec:questions} presents several questions arising from
this work. Although the two models share a common framework, their
proofs are independent. 

\section{Preliminaries}\label{sec:prelim}

\textbf{Random walks on countable groups.} Consider an infinite countable group $G$ with neutral element $e$, and the (right) random walk $(Y_n)_{n\in\N}$ on $G$ with step distribution $\mu\in ~\textsf{Prob}(G)$: for every $n\in\N$, $Y_n = \eta_1\eta_2\cdots\eta_n$ where $(\eta_k)_{k\in\N}$ is an i.i.d.~sequence of $G$-valued random variables with distribution $\mu$. So $(Y_n)_n$ is a Markov chain on $G$ with transition matrix $P=(\mu(x^{-1}y))_{x,y\in G}$, and the $n$-step transition probabilities, for $n\in \N$ and $x,y\in G$, are $\Prob(Y_n = y|Y_0=x) = \mu^{(n)}(x^{-1}y)$, where $\mu^{(n)}$ is the $n$-fold convolution of $\mu$. For the random walk with step distribution $\mu$ on $G$, we use both $(Y_n)_{n\in\N}$ or $(G,\mu)$. We say that $\mu$ is nondegenerate if it generates $G$ as a semigroup. As in \cite{golubeva2024asymptotic}, for $\alpha\in(0,\infty)\setminus\{1\}$, the \emph{asymptotic $\alpha$-R\'enyi entropy} of $(G,\mu)$, for a nondegenerate measure $\mu$ on $G$, is 
\[
\renyi{\alpha}(\mu)=\lim_{n\to\infty}\frac{H_\alpha(\mu^{(n)})}n.
\]
For finite positive $\alpha\neq 1$, existence of the limit follows from
subadditivity, and basic properties of $\renyi{\alpha}(\mu)$, such as continuity on both intervals $[0,1]$ and $(1,\infty]$, and monotonicity on $[0,\infty]$ are established in
 \cite[Theorem 1.1]{golubeva2024asymptotic}.

\textbf{R\'enyi entropies.} 
For a finitely supported probability measure $\nu$ on a countable group $G$,
the $\alpha$-R\'enyi entropy, for $\alpha\in(0,\infty)\setminus\{1\}$ is
\begin{equation}\label{def:Renyi_entropy} 
H_\alpha(\nu)=\frac{1}{1-\alpha}\log\sum_{x\in G}\nu(x)^\alpha,
\end{equation}
as first introduced in \cite{PaperRenyi}.
For the boundary values and for $\alpha=1$, we set
\[
H_0(\nu)=\log|\operatorname{supp}\nu|,\qquad H_1(\nu)=-\sum_{x\in G}\nu(x)\log\nu(x),\qquad H_\infty(\nu)=-\log\max_{x\in G}\nu(x),
\]
with $0\log0=0$.
We also refer to the $\alpha$-R\'enyi entropy as the \emph{entropy of order
$\alpha$}. For a probability measure $\nu$ on $G$, the quantity
$\exp H_\alpha(\nu)$ can be interpreted as the effective number of
occupied sites. For a uniform distribution on a finite set, it equals
the cardinality of that set. For nonuniform distributions, the order
$\alpha$ determines the relative weight assigned to sites according to
their distribution. At $\alpha=0$, only the support of $\nu$ matters. For
$0<\alpha<1$, sites of small distribution receive relatively greater weight,
whereas for $\alpha>1$, sites of large distribution have a greater influence
on the entropy. For $\alpha>1$ and any nonzero finite measure $\nu$ on $G$, we have
\[
\bigl(\max_{x\in G}\nu(x)\bigr)^\alpha
\leq \sum_{x\in G}\nu(x)^\alpha
\leq \bigl(\max_{x\in G}\nu(x)\bigr)^{\alpha-1}\nu(G),
\]
and consequently
\begin{equation}\label{eq:bound_infty}
\frac{\alpha-1}{\alpha}H_\alpha(\nu)
\leq H_\infty(\nu)
\leq H_\alpha(\nu)+\frac{\log\nu(G)}{\alpha-1}.
\end{equation}
In particular, for a probability measure $\nu$, this reduces to $\frac{\alpha-1}{\alpha}H_\alpha(\nu)\leq H_\infty(\nu)\leq H_\alpha(\nu)$.

\textbf{Asymptotic R\'enyi entropy.}
For $\alpha\in[0,\infty]$, the $\alpha$-asymptotic R\'enyi entropy of $\mu$ is $\renyi{\alpha}(\mu):=\lim_{n\to\infty}H_\alpha(\mu^{(n)})/n$. To show that the limit exists set
\[
P_{n,\alpha}:=\sum_x\mu^{(n)}(x)^\alpha,
\]
and in the boundary cases write
\[
P_{n,0}=\log|\operatorname{supp}\mu^{(n)}|,\qquad P_{n,1}=-\sum_{x\in G}\mu^{(n)}(x)\log\mu^{(n)}(x),\qquad P_{n,\infty}=-\log\max_{x\in G}\mu^{(n)}(x).
\]
For every $x\in G$ and $m,n\in \N$ it holds $ \mu^{(n+m)}(x)=\sum_y\mu^{(n)}(y)\mu^{(m)}(y^{-1}x)$.
For a finite set of nonnegative numbers, the power of their sum
is at most the sum of their powers when $0<\alpha<1$, and at least that
sum when $\alpha>1$, so applying this inequality for each $x\in G$ and then
summing up gives
\[
 P_{n+m,\alpha}\begin{cases}
 \leq P_{n,\alpha}P_{m,\alpha},&0\leq\alpha\leq1,\\
 \geq P_{n,\alpha}P_{m,\alpha},&1<\alpha\leq\infty.
 \end{cases}
\]
Submulitplicativity for $\alpha\in\{0,1\}$ and supermultiplicativity for $\alpha=\infty$ follow immediately. Thus $(P_{n,\alpha})_n$ is submultiplicative for $0\leq\alpha\leq1$ and supermultiplicative for $\alpha\in (1,\infty)$. Taking logarithms and dividing by $1-\alpha$ whenever $\alpha\in(0,\infty)\setminus\{1\}$  yields, in both cases, $  H_\alpha(\mu^{(n+m)})\leq H_\alpha(\mu^{(n)})+H_\alpha(\mu^{(m)})$,
and Fekete's lemma gives, for every finite $\alpha\geq0$,
\begin{equation}\label{eq:limits_alpha_entr}
  \renyi{\alpha}(\mu)=\lim_n\frac{H_\alpha(\mu^{(n)})}{n}
             =\inf_{n\geq1}\frac{H_\alpha(\mu^{(n)})}{n}.   
\end{equation}
For given $\mu$, the function $\alpha\mapsto \renyi{\alpha}(\mu)$ is upper semi-continuous. The infimum characterization of $\renyi{\alpha}$ gives, for every $n\geq1$ and $\alpha>1$ that $H_\alpha(\mu^{(n)})\geq n \renyi{\alpha}(\mu)$, and since $1-\alpha<0$, the definition of the
 R\'enyi entropy implies $\log P_{n,\alpha}=(1-\alpha)H_\alpha(\mu^{(n)})\leq-(\alpha-1)n \renyi{\alpha}(\mu)$,
which gives
\begin{equation}\label{eq:big_a_sum_bound}
 P_{n,\alpha}\leq e^{-(\alpha-1)n\renyi{\alpha}(\mu)}\qquad \text{for } \alpha>1.
\end{equation}
In view of \eqref{eq:bound_infty},  the extreme case $\alpha=\infty$ fulfills
the following identity: for $\alpha>1$ 
\begin{equation}\label{eq:bound_infty_asy}
\frac{\alpha-1}{\alpha}\renyi{\alpha}(\mu)\leq\renyi{\infty}(\mu)\leq \renyi{\alpha}(\mu).
\end{equation}

 \textbf{Galton-Watson trees.}
Fix a probability distribution $\pi$ on $\N_0$ and
let $\xi$ be a random variable with law $\pi$. We consider in this paper only the supercritical case in which $1<\rho:=\E\xi=\sum_{k\geq0}k\pi(k)<\infty$.
Starting from a single individual $\emptyset$, let each individual produce
an independent number of children with distribution $\pi$. The resulting genealogy is a rooted Galton--Watson tree, denoted by $\GWT$. If $v$ lies in
generation $n$, we write $|v|=n$ and denote its ancestor in generation
$j$ by $v_j$, so that $v_0=\emptyset$ and $v_n=v$. Set
\[
 \GWT_n:=\{v\in\GWT:|v|=n\},\qquad Z_n:=\#\GWT_n,\qquad Z_0=1.
\]
In the supercritical regime, the survival event $\{Z_n>0\text{ for all }n\geq0\}$ has positive probability. As all our results are stated on this event, we assume throughout the paper that $\pi(0)=0$, a standard assumption in the theory of supercritical branching random walks that ensures almost sure survival. The normalized population size $W_n:=Z_n/\rho^n$ is a nonnegative martingale. Under the moment condition $\E[\xi\log^+\xi]<\infty$, the Kesten--Stigum theorem \cite{Kesten-Stigum} yields $\lim_{n\to\infty}W_n= W$ almost surely, where $W$ is finite and strictly positive almost surely. In particular, $n^{-1}\log Z_n\to\log\rho$ almost surely.

\textbf{Branching random walks (shortly BRW).}
BRW on $G$ with offspring distribution
$\pi\in\textsf{Prob}(\mathbb{N}_0)$ and step distribution $\mu\in\textsf{Prob}(G)$, denoted by $\mathrm{BRW}(G,\pi,\mu)$,
is a random walk indexed by a Galton--Watson tree $\GWT$
with offspring distribution $\pi$. Conditional on $\GWT$,
assign to each non-root vertex $v$ an independent increment
$\zeta_v$ with law $\mu$. Write $\zeta_\emptyset$ for the
position of the root particle and set $\zeta_\emptyset=e$ unless
otherwise specified.
For a vertex $v$ in generation $n$, let
$\emptyset=v_0,v_1,\ldots,v_n=v$ be the path from the root to $v$. The position of the particle at $v$ is
$X_v=\zeta_\emptyset\,\zeta_{v_1}\cdots\zeta_{v_n}$.
With the root starting at $e$, the conditional law of $X_v$
given $\GWT$ is the $n$-fold convolution $\mu^{(n)}$. We write $\mathcal{F}_n$ for the sigma algebra generated by the first $n$ steps of $\BRW(G,\pi,\mu)$. The mass distribution of the branching random walk in generation $n$ is given by
\[
M_n:=\sum_{v\in\GWT_n}\delta_{X_v}.
\]
For each $x\in G$, we write $M_n(x):=M_n(\{x\})$ for the number of individuals in generation $n$ located at $x$, and We consider two normalizations of $M_n$,
\[
\M_n:=\frac{1}{\rho^n}M_n
\quad \text{and} \quad
\overline M_n:=\frac{1}{Z_n}M_n,
\]
both of which we refer to as empirical distributions of the branching random walk $\BRW(G,\pi,\mu)$.
Observe that $\overline M_n$ is a random probability measure, with $\overline M_n(G)=1$, whereas $\M_n$ is a random measure of total mass $\M_n(G)=W_n$. Both measures have expectation $\mu^{(n)}$, in the sense that, for every $A\subseteq G$, $\E\big[\M_n(A)\big]=\E\big[\overline M_n(A)\big]=\mu^{(n)}(A)$. More generally, for every $n\in\N$ and every measurable function $f:G^n\to\mathbb R$, we have the following identity, known as the \emph{many-to-one formula},
\begin{equation}\label{eq:many-to-one}
    \E\Big[\sum_{v\in\GWT_n}f(X_{v_1},X_{v_2},\dots,X_v)\Big]
    = \rho^n\E\big[f(Y_1,Y_2,\dots,Y_n)\big].
\end{equation}
This identity follows by conditioning on $\GWT$ and observing that, conditionally on $\GWT$, the ancestral trajectory $(X_{v_1},X_{v_2},\dots,X_v)$ of each $v\in\GWT_n$ has the same distribution as $(Y_1,Y_2,\dots,Y_n)$, together with the fact that $\E[Z_n]=\rho^n$. See \cite{harris2014manytofewlemmamultiplespines} for generalizations of \emph{many-to-few formula}.
Finally, the two empirical distributions differ only by a random multiplicative factor, namely $\M_n=W_n\overline M_n$, and  consequently, their $\alpha$-R\'enyi entropies satisfy
\begin{equation}\label{eq:normalization}
    H_{\alpha}(\M_n)=H_{\alpha}(\overline M_n)
    +\frac{\alpha}{1-\alpha}\log W_n,
    \qquad \alpha\in(0,\infty)\setminus\{1\}.
\end{equation}
Under the moment assumption $\E[\xi\log^+\xi]<\infty$, the Kesten--Stigum theorem ensures that $W_n$ converges almost surely to a finite, strictly positive limit. Hence, the correction term $\frac{\alpha}{1-\alpha}\log W_n$ is $o(n)$ almost surely. Dividing \eqref{eq:normalization} by $n$ and letting $n\to\infty$, we conclude that the two normalizations of $M_n$ yield the same asymptotic $\alpha$-R\'enyi entropy, that is,
\[
\renyi{\alpha}(\M_n)
:=\lim_{n\to\infty}\frac{H_{\alpha}(\M_n)}{n}
=\lim_{n\to\infty}\frac{H_{\alpha}(\overline M_n)}{n}
=:\renyi{\alpha}(\overline M_n),
\qquad \alpha\in(0,\infty)\setminus\{1\},
\]
almost surely, whenever either of the two limits exists.

\textbf{Independent random walks.}
To study the effect of spatial dependencies in $\BRW(G,\pi,\mu)$ on the asymptotic $\alpha$-R\'enyi entropy, we also consider an independent model. Set $N_n:=\lfloor\rho^n\rfloor$ and let $Y_{n,1},\ldots,Y_{n,N_n}$ be independent random walks on $G$ with step distribution $\mu$, that start at $e$.  As in the branching setting, define
$$
\mathcal M_n:=\sum_{j=1}^{N_n}\delta_{Y_{n,j}},
\qquad \Mi_n:=\frac{\mathcal M_n}{N_n}, 
$$
so $\mathcal M_n(x):=\mathcal M_n(\{x\})$ counts the number of independent random walks started at $e$ that are at $x$ after $n$ steps, and $\Mi_n$ is the corresponding empirical probability measure on $G$.

\textbf{Assumptions.} While the assumptions vary across the different parts of Theorems~\ref{thm:main_branching} and~\ref{thm:main_independent}, we collect here the assumptions common to all of them. Throughout the paper, we restrict our attention to the supercritical regime, i.e., $\rho>1$.
\begin{enumerate}[label = (A\arabic*)]
\setlength\itemsep{0em}
    \item\label{ass: finite entropy} The step distribution $\mu$ has finite support, i.e. $\#\{x\in G:\,\mu(x)>0\}<\infty$.
    \item\label{ass: almost sure survival}  Every particle has at least one offspring almost surely, i.e., $\pi(0)=0$.
    \item\label{ass: sec mom GW} The offspring distribution $\pi$ satisfies the Kesten--Stigum moment condition \cite{Kesten-Stigum}, i.e., $\sum_{k=1}^\infty k\log k\,\pi(k)<\infty$.
\end{enumerate}
Under assumptions~\ref{ass: almost sure survival} and~\ref{ass: sec mom GW}, the mean offspring number $\rho=\E[\xi]$ is finite, and the Kesten--Stigum theorem \cite{Kesten-Stigum} ensures that the population martingale $W_n=Z_n/\rho^n$ converges almost surely to a finite, strictly positive limit $W$.


\section{The case $\alpha\in (1,\infty]$}\label{sec:large_alpha}

In this section, we prove Theorems~\ref{thm:main_branching}\eqref{branching_large_alpha} and~\ref{thm:main_independent}\eqref{indep_large_alpha}. We first treat the case \(\alpha<\infty\) separately for independent and branching random walks. The extension to \(\alpha=\infty\) then follows directly from \eqref{eq:bound_infty} and \eqref{eq:bound_infty_asy}.

\subsection{Independent random walks for $\alpha \in (1, \infty)$}\label{sec:large_a_ind}
For independent random walks, we introduce the notation
\[
\mathcal{S}_{n,\alpha}:=\sum_{x\in G}\mathcal M_n(x)^\alpha,
\qquad \alpha\geq 0.
\]
By the definition of the $\alpha$-R\'enyi entropy,
\[
H_{\alpha}(\Mi_n)=\frac{\log \mathcal{S}_{n,\alpha}-\alpha\log N_n}{1-\alpha},
\]
and since $\lim_{n\to\infty}n^{-1}\log N_n=\log\rho$, the proof of \Cref{thm:main_independent}\eqref{indep_large_alpha} reduces to showing  that almost surely
\begin{equation}\label{eq:ind_Sn_limit}
    \lim_{n \to \infty} \frac{\log \mathcal{S}_{n,\alpha}}{n}
    =(1-\alpha)\min\{\log \rho, \renyi{\alpha}(\mu)\}+\alpha\log \rho.
\end{equation}

\begin{proof}[Proof of Theorem \ref{thm:main_independent}\eqref{indep_large_alpha} for $\alpha \in (1,\infty)$] Fix $1<\alpha<\infty$. For every $x\in G$ the random variable $\mathcal M_n(x)$ is binomial, i.e. $\mathcal M_n(x)\sim\operatorname{Bin}(N_n,\mu^{(n)}(x))$ with mean $N_n\mu^{(n)}(x)$, thus by Lemma \ref{lem:binomial_moment} and linearity of the expectation 
\begin{equation}\label{eq:ind_moment} 
\E[\mathcal{S}_{n,\alpha}]=\sum_{x\in G} \E\big[\mathcal M_n(x)^\alpha\big]
\leq \sum_{x\in G} C_\alpha\big(N_n\mu^{(n)}(x)+N_n^{\alpha}\mu^{(n)}(x)^{\alpha}\big)
= C_\alpha(N_n+N_n^\alpha P_{n,\alpha}),
\end{equation}
where $C_\alpha$ is a constant depending only on $\alpha$. Since $\alpha>1$,  $\Mi_n(x)^\alpha\geq \Mi_n(x)$, and thus  $\mathcal{S}_{n,\alpha}\geq N_n$.

\textit{Small population regime.} Assume $\log\rho\leq \renyi{\alpha}(\mu)$. Then by \eqref{eq:big_a_sum_bound}
\[
N_n^\alpha P_{n,\alpha}\leq N_n\big(N_ne^{-\renyi{\alpha}(\mu)n}\big)^{\alpha-1}
    \leq N_n\big(\rho e^{-\renyi{\alpha}(\mu)}\big)^{n(\alpha-1)} \leq N_n,
\]
which together with \eqref{eq:ind_moment} gives 
$\E[\mathcal{S}_{n,\alpha}]\leq2C_\alpha N_n$. Fix $\gamma>1$; then by Markov's inequality 
\[
\Prob\big(\mathcal{S}_{n,\alpha}>n^\gamma N_n\big) \leq\frac{2 C_\alpha}{n^\gamma},
\]
and the right-hand side is summable in $n$, so  Borel--Cantelli lemma implies
that, almost surely, $  N_n\leq \mathcal{S}_{n,\alpha}\leq n^\gamma N_n$,
for $n$ large enough, which together with
\eqref{eq:ind_Sn_limit} and $\lim_n\log N_n/n=\log\rho$ proves the claim for 
$\rho\leq e^{\renyi{\alpha}(\mu)}$, including  $\log\rho= \renyi{\alpha}(\mu)$.

\textit{Large population regime.} Assume $\log\rho>\renyi{\alpha}(\mu)$. Since $\lim_n H_{\alpha}(\mu^{(n)})/n= \renyi{\alpha}(\mu)$ almost surely, by the definition of $P_{n,\alpha}$ and $H_{\alpha}(\mu^{(n)})$ we get almost surely
\[
\frac{N_n^{1-\alpha}}{P_{n,\alpha}} =\exp\{(\alpha-1)(H_{\alpha}(\mu^{(n)})-\log N_n)\}\to 0, \qquad \text{as }n\to \infty.
 \]
 Using again \eqref{eq:ind_moment}, we obtain
 \[
  \E[\mathcal{S}_{n,\alpha}]\leq C_\alpha {N_n}^\alpha \big(
    {N_n}^{1-\alpha} + P_{n,\alpha} \big)
    =C_\alpha {N_n}^\alpha P_{n, \alpha}\Big(
    \frac{{N_n}^{1-\alpha}}{P_{n,\alpha}} + 1 \Big)\leq C'_{\alpha}{N_n}^\alpha P_{n, \alpha}
 \]
 for sufficiently large $n$, where $C_\alpha'$ is a constant depending only on $\alpha$.
 As in the small population case, fix $\gamma>1$. By Markov's inequality,
 $ \Prob(
    \mathcal{S}_{n,\alpha}>n^\gamma P_{n,\alpha} {N_n}^\alpha)\leq C'_{\alpha}/n^\gamma$.
Since the right-hand side is summable, the Borel--Cantelli lemma yields
\begin{equation}\label{eq:ind_upper_big_a} 
     \mathcal{S}_{n,\alpha}\leq n^\gamma {N_n}^\alpha P_{n,\alpha}
\end{equation}
almost surely, for $n$ sufficiently large. For a lower bound on $\mathcal{S}_{n,\alpha}$,
choose $\varepsilon>0$ with $\renyi{\alpha}(\mu)+3\varepsilon<\log\rho$, and set
\[
A_n=\big\{x\in G:\mu^{(n)}(x)\geq e^{-n(\log\rho-2\varepsilon)}\big\}.
\]
For $x\notin A_n$, using $ \mu^{(n)}(x)^\alpha
    \leq \mu^{(n)}(x)e^{-n(\alpha-1)(\log \rho -2\varepsilon)}$, we obtain
$\sum_{x\notin A_n}\mu^{(n)}(x)^\alpha \leq e^{-n(\alpha-1)(\log\rho-2\varepsilon)}$,
which together with $\lim_n H_\alpha(\mu^{(n)})/n=\renyi{\alpha}(\mu)$, for large $n$ gives
\[
    P_{n,\alpha}
    =e^{-(\alpha-1)H_\alpha(\mu^{(n)})}
    \geq e^{-n(\alpha-1)(\renyi{\alpha}(\mu)+\varepsilon)}.
\]
Therefore $\big(\sum_{x\notin A_n}\mu^{(n)}(x)^\alpha\big)/P_{n,\alpha}
    \leq     e^{-n(\alpha-1)(\log \rho -\renyi{\alpha}(\mu)-3\varepsilon)}
    \to 0$ as $n\to\infty$, and in particular $n$ large enough, $\sum_{x\in A_n}\mu^{(n)}(x)^\alpha\geq P_{n,\alpha}/2$. Moreover,  since every $x\in A_n$ has mass at least $e^{-n(\log \rho -2\varepsilon)}$, we have  
    $1 \geq\sum_{x\in A_n}\mu^{(n)}(x)\geq |A_n|\,e^{-n(\log \rho-2\varepsilon)}$
    and thus $|A_n|\leq e^{n(\log\rho-2\varepsilon)}$.
Recall that $\mathcal{M}_n(x)$ has binomial distribution with mean
$N_n\mu^{(n)}(x)$. Since $N_n\geq\rho^n/2$ for all sufficiently large $n$, for
every $x\in A_n$ we have $   N_n\mu^{(n)}(x)\geq e^{2\varepsilon n}/2$.
Recall that for a binomial random variable with mean $\lambda=Np$, for every $\delta\in(0,1)$, the Chernoff bound holds $\Prob\bigl(Z\leq(1-\delta)\lambda\bigr) \leq \exp\{-\delta^2\lambda/2\}$.
This Chernoff bound together with a union bound gives
\[
\Prob\bigl(\exists x\in A_n: \mathcal M_n(x)<N_n\mu^{(n)}(x)/2\bigr) \leq\exp\{n(\log\rho-2\varepsilon)-e^{2\varepsilon n}/16\},
\]
and the right-hand side is summable. Therefore, Borel-Cantelli gives, eventually almost surely that $ \mathcal M_n(x)\geq N_n\mu^{(n)}(x)/2$. Dividing by $N_n$ we conclude that almost surely, for all sufficiently large $n$ and every $x\in A_n$, it holds   $ \Mi_n(x)=\mathcal{M}_n(x)/N_n\geq \mu^{(n)}(x)/2$, which together with
 $\sum_{x\in A_n}\mu^{(n)}(x)^\alpha\geq P_{n,\alpha}/2$ yields
 \begin{equation}\label{eq:ind_lower_big_a} 
 \mathcal{S}_{n,\alpha}\geq {N_n}^\alpha \sum_{x\in A_n}\Mi_n(x)^\alpha\geq 2^{-\alpha}N_n^\alpha \sum_{x\in A_n}\mu^{(n)}(x)^\alpha \geq2^{-(\alpha+1)}N_n^\alpha P_{n,\alpha}.\end{equation}
Then \eqref{eq:ind_upper_big_a} and \eqref{eq:ind_lower_big_a} together finally yield
$ {N_n}^\alpha 2^{-(\alpha+1)}P_{n,\alpha} \leq \mathcal{S}_{n,\alpha}\leq n^\gamma {N_n}^\alpha P_{n,\alpha}$,
which together with \eqref{eq:ind_Sn_limit} and $\rho>e^{\renyi{\alpha}(\mu)}$ prove the claim in the large population case for independent random walks.
\end{proof}


\subsection{Branching random walks for $\alpha \in (1, \infty)$} \label{sec:large_a_brw}
Analogously to the independent random walks case, set
\[
S_{n,\alpha}=\sum_{x\in G}M_n(x)^\alpha.
\]
Since $H_{\alpha}(\M_n)=(\log S_{n,\alpha}-\alpha n\log\rho)/(1-\alpha)$, it is enough to show that 
\begin{equation}\label{eq:brw_Sn_limit}
    \lim_{n \to \infty} \frac{\log S_{n,\alpha}}{n}=(1-\alpha)\min\{\log \rho, \renyi{\alpha}(\mu)\}+ \alpha \log \rho.
\end{equation}
Proving equation \eqref{eq:brw_Sn_limit} covers also $\lim_n H_{\alpha}(\overline M_n)/n$
in view of \eqref{eq:normalization}. 
Recall that
$\lim_n\log Z_n/n=\log\rho$ almost surely, and
\begin{equation} \label{eq:HM-small-alpha}
 \frac{H_{\alpha}(\overline M_n)}n
 =\frac{\log S_{n,\alpha}-\alpha\log Z_n}{(1-\alpha)n}.
\end{equation}
For $P_{n,\alpha}=\sum_{x\in G}\mu^{(n)}(x)^\alpha$ we have
\begin{equation}\label{eq:strong_proof_P_rate}
    \lim_{n\to\infty}\frac1n\log P_{n,\alpha}=(1-\alpha)\renyi{\alpha}(\mu).
\end{equation}

\begin{proof}[Proof of Theorem \ref{thm:main_branching}\eqref{branching_large_alpha} for $\alpha \in (1,\infty)$]
It suffices to determine the exponential rate of $S_{n,\alpha}$, since
the assumed $\alpha$-moment implies the logarithmic offspring moment and Kesten-Stigum holds.

\textit{Decomposition of the branching process in blocks.} 
Fix $\varepsilon>0$ and a block length $L\geq1$, to be chosen later.  For
$n\geq L$, write $m=n-L$ and condition
on the branching random walk up to generation $L$.  Denote the sigma-algebra generated by the first $L$ steps of the branching random walk by $\mathcal F_L$, and  for $u\in\GWT_L$, define the restarted counting measure
$M_m^{(u)}=\sum_{v\in\GWT_m^{(u)}}\delta_{X_u^{-1}X_v}$,
where $\GWT_m^{(u)} = \{v\geq u:\,|v|=n\}$. By the strong Markov property, conditionally on $\mathcal F_L$, the random measures $M_m^{(u)}$ for $u\in\GWT_L$, are independent copies
of $M_m$, and for every $x\in G$ we have
\begin{equation}\label{eq:brw_small_rho_subtree_decomposition}
M_n(x)=\sum_{u\in\GWT_L}M_m^{(u)}(X_u^{-1}x).
\end{equation}
In particular, for every $x\in G$, the random variables
$M_m^{(u)}(X_u^{-1}x)$ for $u\in\GWT_L$ are conditionally independent, and so conditioned on $\mathcal F_L$ and on $\GWT_m^{(u)}$, every $v\in\GWT_m^{(u)}$ has displacement from $u$ distributed as $\mu^{(m)}$, thus $X_u^{-1}X_v\sim\mu^{(m)}$. Therefore
\begin{align}
    \E\Big[M_m^{(u)}(X_u^{-1}x)\mid\mathcal F_L\Big]&=\E\Big[
      \sum_{v\in\GWT_m^{(u)}}\Prob(X_v=x\mid\mathcal F_L,\GWT_m^{(u)})
      \mathrel{\Big|}\mathcal F_L
      \Big]\nonumber \\
    &=\E\Big[\#\GWT_m^{(u)}\mid\mathcal F_L\Big]\mu^{(m)}(X_u^{-1}x)
    =\rho^m \mu^{(m)}(X_u^{-1}x).
    \label{eq:brw_small_rho_conditional_mean}
\end{align}
For fixed $x\in G$, applying Lemma~\ref{lem:independent_nonnegative_sum_moment}, conditionally on
$\mathcal F_L$, to the variables in \eqref{eq:brw_small_rho_subtree_decomposition}, and using
\eqref{eq:brw_small_rho_conditional_mean}, we obtain
\[
   \E\big[M_n(x)^\alpha\mid\mathcal F_L\big]
   \leq C_\alpha\Big\{\rho^{\alpha m}\Big(\sum_{u\in\GWT_L}\mu^{(m)}(X_u^{-1}x)\Big)^\alpha
    +\sum_{u\in\GWT_L}\E\Big[M_m^{(u)}(X_u^{-1}x)^\alpha
    \mid\mathcal F_L\big]\Big\}.
\]
By summing over $x\in G$ in the second term of the right-hand side above, for each $u\in \GWT_L$, we get $Z_L\E[S_{m,\alpha}]$, thus summing over $x\in G$ above yields
\begin{equation}
\E[S_{n,\alpha}\mid\mathcal F_L]
\leq C_\alpha\Big\{\rho^{\alpha m}\sum_{x\in G}
\Big(\sum_{u\in\GWT_L}\mu^{(m)}(X_u^{-1}x)\Big)^\alpha
+Z_L\E[S_{m,\alpha}]\Big\}.
\label{eq:brw_small_rho_conditional_S}
\end{equation}    
We estimate the first term. For $y\in G$, the random variable $M_L(y)$ counts the number of particles in generation $L$ with displacement $y$, thus the inner sum is
\[
\sum_{u\in\GWT_L}\mu^{(m)}(X_u^{-1}x)=\sum_{y\in G}M_L(y)\mu^{(m)}(y^{-1}x)=(M_L*\mu^{(m)})(x),
\]
which together with Young's convolution inequality yields
\begin{equation*}
    \sum_{x\in G}
    \Big(\sum_{u\in\GWT_L}\mu^{(m)}(X_u^{-1}x)\Big)^\alpha
    =\|M_L*\mu^{(m)}\|_\alpha^\alpha \leq\|M_L\|_1^\alpha\|\mu^{(m)}\|_\alpha^\alpha
      =Z_L^\alpha P_{m,\alpha}.
\end{equation*}
Finally, taking expectations in \eqref{eq:brw_small_rho_conditional_S}, and using the previous inequality gives,  for every $\rho>1$
\begin{equation}\label{eq:brw_small_rho_block_recursion}
    \E[S_{n,\alpha}]\leq C_\alpha\Big(\E[Z_L^\alpha]\rho^{\alpha m}P_{m,\alpha}
    +\rho^L\E[S_{m,\alpha}]\Big).
 \end{equation}
\textit{Small population case.}  Assume $\log\rho\leq\renyi{\alpha}(\mu)$. Let $C_\alpha\geq2$ be the constant in Lemma~\ref{lem:independent_nonnegative_sum_moment}.
The deterministic lower bound $S_{n,\alpha}\geq Z_n$ is immediate. We prove that,
for every $\varepsilon>0$, eventually almost surely,
\begin{equation}\label{eq:brw_small_rho_upper_bound}
S_{n,\alpha}\leq\rho^n e^{\varepsilon n}.
\end{equation}
Equation \eqref{eq:big_a_sum_bound} gives
$\rho^{\alpha m}P_{m,\alpha}\leq\rho^m$.  With $ a_L=C_\alpha \E[Z_L^\alpha]/\rho^{L}$ and $b_n=\E[S_{n,\alpha}]/\rho^{n}$
we have $b_n\leq a_L+C_\alpha b_{n-L}$, for $n\geq L$. Iterating this inequality, for $0\leq j\leq L$ and $q\geq 0$, 
\[
b_{j+qL}\leq C_\alpha^q b_j+a_L\sum_{i=0}^{q-1}C_\alpha^i \leq C_\alpha^q\Big(b_j+\frac{a_L}{C_\alpha-1}\Big).
\]
Define $K_L:=\max_{0\leq j<L}\big(b_j+a_L/(C_\alpha-1)\big)<\infty.$
Writing $n=j+qL$ and using $C_\alpha^q\leq C_\alpha^{n/L}$, gives $\E[S_{n,\alpha}]
    \leq K_L\rho^n C_\alpha^{n/L}$ for $n\geq0$.
Choosing $L$ large enough so that $L^{-1}\log C_\alpha<\varepsilon/2$, Markov's inequality
implies
\[
    \Prob\big(S_{n,\alpha}>\rho^ne^{\varepsilon n}\big)
    \leq K_L \exp\Big\{-n\Big(\varepsilon-
    \frac{\log C_\alpha}{L}\Big)\Big\}
    \leq K_Le^{-\varepsilon n/2},
\]
which together with Borel--Cantelli lemma yields \eqref{eq:brw_small_rho_upper_bound} for
 $n$ large enough, almost surely. Using this upper bound with $\varepsilon=1/k$ for $k\in\mathbb N$, and intersecting a countable family of probability one events, the lower bound $S_{n,\alpha}\geq Z_n$ together with Kesten-Stigum implies \eqref{eq:brw_Sn_limit}, which shows
$ \lim_n H_\alpha(\M_n)/n=\log\rho$ almost surely.

\textit{Large population case.} Assume $\log\rho > \renyi{\alpha}(\mu)$.
We establish \eqref{eq:brw_Sn_limit} by deriving upper and lower bounds on S$_{n,\alpha}$ with matching exponential growth rates.

\textit{Upper bound for $S_{n,\alpha}$.} We prove that, for any fixed $\gamma>1$, for all sufficiently large $n$, 
\begin{equation}\label{eq:upper_bnd_s_large_rho}
    S_{n,\alpha}\leq n^\gamma\rho^{\alpha n}P_{n,\alpha}.
\end{equation}
For fixed $L$ and $m=n-L$, since $P_{n,\alpha}$ is supermultiplicative, we have $\rho^{\alpha m}P_{m,\alpha}\leq \rho^{\alpha n}P_{n,\alpha}/(\rho^{\alpha L}P_{L,\alpha})$ and $\rho^L\rho^{\alpha m}P_{m,\alpha}\leq \rho^{(1-\alpha)L}\rho^{\alpha n}P_{n,\alpha}/P_{L,\alpha}$
which using \eqref{eq:strong_proof_P_rate} implies
\[\lim_{L\to\infty}\frac1L\log\Big(\frac{\rho^{-(\alpha-1)L}}{P_{L,\alpha}}\Big)
    =(1-\alpha)\log\rho-\lim_{L\to\infty}\frac1L\log P_{L,\alpha}
    =(1-\alpha)(\log \rho -\renyi{\alpha}(\mu))<0,
\]
thus $\lim_{L\to\infty}\rho^{(1-\alpha)L}/P_{L,\alpha}=0$. Define $a_L=C_\alpha\rho^{-\alpha L}\E[Z_L^\alpha]/P_{L,\alpha}$ and $b_L=C_\alpha\rho^{(1-\alpha)L}/P_{L,\alpha}$,
and choose $L$ large enough such that $b_L<1$. From the finiteness of the $\alpha$-moment, we also have $a_L<\infty$. The recursion \eqref{eq:brw_small_rho_block_recursion} yields
\[
    \E[S_{n,\alpha}]\leq a_L\rho^{\alpha n}P_{n,\alpha}+C_\alpha\rho^L\E[S_{n-L,\alpha}].
\]
Choosing $K_L\geq a_L/(1-b_L)$ large enough such that $\E[S_{j,\alpha}]\leq K_L\rho^{\alpha j}P_{j,\alpha}$ for $0\leq j<L$, and iterating the previous equation in each residue class modulo $L$, shows that for $n\geq 0$, $\E[S_{n,\alpha}]\leq K_L \rho^{\alpha n }P_{n,\alpha}$.
This inequality can be easily proven by induction over $q$, using that every $n$ can be written as $n=j+qL$, while the induction base follows from the choice of $K_L$.
For any fixed $\gamma>1$,  Markov's inequality gives
\[
    \Prob\big(S_{n,\alpha}>n^\gamma\rho^{\alpha n}P_{n,\alpha}\big)\leq\frac{K_L}{n^\gamma},
\]
which together with Borel--Cantelli proves \eqref{eq:upper_bnd_s_large_rho}.

\textit{Lower bound for $S_{n,\alpha}$.} We want to recover the exponential growth rate $\rho^{\alpha n}P_{n,\alpha}$. Defining
\[
 A_{n,\alpha}:=\sum_{x\in G}M_n(x)\mu^{(n)}(x)^{\alpha-1},
\]
and using the many-to-one formula \eqref{eq:many-to-one}, we get $\E [A_{n,\alpha}]=\rho^n P_{n,\alpha}$, which by H\"older's inequality with exponents $\alpha$ and $\alpha/(\alpha-1)$ yields 
\begin{equation}\label{eq:upper_an-alpha}
 A_{n,\alpha}^\alpha
 \leq S_{n,\alpha}P_{n,\alpha}^{\alpha-1}.
\end{equation}
Together with the upper bound $ \E[S_{n,\alpha}]\leq K_L \rho^{\alpha n }P_{n,\alpha}$ established previously, we get
 \[
 \E [A_{n,\alpha}^\alpha] \leq P_{n,\alpha}^{\alpha-1}\E [S_{n,\alpha}]
 \leq K_L\rho^{\alpha n}P_{n,\alpha}^{\alpha} =K_L\E[A_{n,\alpha}]^\alpha,
 \]
 thus  $A_{n,\alpha}/\E [A_{n,\alpha}]$ has mean one and 
$\alpha$-moment bounded uniformly in $n$, and this will be used in bounding the probability of $A_{n,\alpha}$ to be concentrated around its mean.
 Defining $E_n=\{A_{n,\alpha}\geq \E [A_{n,\alpha}]/2\}$, we prove a uniform lower bound on $\Prob(E_n)$. Clearly,
$\E[A_{n,\alpha}\mathbf{1}_{E_n}]\geq \E [A_{n,\alpha}]/2$. By Hölder's inequality
together with the previous inequality gives
\[
\frac12\E [A_{n,\alpha}]\leq \E[A_{n,\alpha}\mathbf{1}_{E_n}]
 \leq\E [A_{n,\alpha}^{\alpha}]^{1/\alpha} \Prob(E_n)^{(\alpha-1)/\alpha}
 \leq K_L^{1/\alpha}\E [A_{n,\alpha}]\Prob(E_n)^{(\alpha-1)/\alpha}.
\]
which implies $ \Prob(E_n)\geq(2^\alpha K_L)^{-1/(\alpha-1)} =p_\alpha>0$.
On the event $E_n$, equation \eqref{eq:upper_an-alpha} rewrites $S_{n,\alpha}\geq2^{-\alpha}\rho^{\alpha n}P_{n,\alpha}$, and consequently, for $n\geq 0$
\begin{equation}\label{eq:strong_proof_one_subtree_S}
 \Prob (S_{n,\alpha}\geq2^{-\alpha}\rho^{\alpha n}P_{n,\alpha})
 \geq p_\alpha,
\end{equation}
and this gives the desired lower bound on $S_{n,\alpha}$ with a probability bounded away from zero.
We  improve this bound to an almost sure bound, by showing that many such good events occur.  Choose $c>3/\log\rho$, put
$k_n=\lceil c\log n\rceil$ and $\ell_n=n-k_n$ for sufficiently large $n$.
Since by Kesten-Stigum $\lim_{n\to\infty}Z_{k_n}/\rho^{k_n}= W>0$ almost surely, we have
\[
 Z_{k_n}\geq(W/2)\rho^{k_n}
\geq(W/2)n^{c\log\rho}\geq n^2.
\] 
For $A_{n,\alpha}$ as defined previously and $u\in\GWT_{k_n}$, define
\[
 A_{\ell_n,\alpha}^{(u)}=\sum_{x\in G}M_{\ell_n}^{(u)}(x)\mu^{(\ell_n)}(x)^{\alpha-1}\qquad \text{and}\qquad
 E_n^{(u)}=\Big\{A_{\ell_n,\alpha}^{(u)}\geq \frac{1}{2}\E[A^{(u)}_{\ell_n,\alpha}]\Big\}.
\]
Conditionally on $\mathcal F_{k_n}$, the random variables $ (A_{\ell_n,\alpha}^{(u)})_{u\in \GWT_{k_n}}$ are independent and distributed as $A_{\ell_n,\alpha}$. Therefore the uniform lower bound $ \Prob\big(E_n^{(u)}\mid\mathcal F_{k_n}\big)
 =\Prob(E_{\ell_n})\geq p_\alpha$ holds.
Denoting by $F_n$ the event that none of the events $E_n^{(u)}$, $u\in\GWT_{k_n}$, occurs, it holds
\[
 \Prob(F_n\mid\mathcal F_{k_n})
 \leq(1-p_\alpha)^{Z_{k_n}}\leq e^{-p_\alpha Z_{k_n}}.
\]
Since the event $\{Z_{k_n}\geq n^2\}$ is $\mathcal F_{k_n}$-measurable, we have $ \Prob(F_n\cap\{Z_{k_n}\geq n^2\})\leq e^{-p_\alpha n^2}$.
The right-hand side is summable, thus by Borel--Cantelli the event $F_n\cap\{Z_{k_n}\geq n^2\}$ occurs only finitely often, almost
surely. But for $n$ large enough we have $Z_{k_n}\geq n^2$, thus  $F_n$ occurs only finitely often. But this implies that eventually there is a successful tree (i.e.~there exists $u\in \GWT_{k_n}$ for which $E_n^{(u)}$ occurs) at every generation $k_n$. If this subtree is rooted at $u$, then $M_n(x)\geq M_{\ell_n}^{(u)}(X_u^{-1}x)$ for every $x$. Monotonicity of the $\alpha$-power for $\alpha>1$ and translation invariance of the sum give
\[
 S_{n,\alpha}\geq
 \sum_xM_{\ell_n}^{(u)}(x)^\alpha
 \geq2^{-\alpha}\rho^{\alpha\ell_n}P_{\ell_n,\alpha},
\]
almost surely on the event $E_n^{(u)}$, where on $E_n^{(u)}$ we have used equation \eqref{eq:upper_an-alpha} rewritten to $\ell_n$ as $S_{\ell_n,\alpha}\geq2^{-\alpha}\rho^{\alpha \ell_n}P_{\ell_n,\alpha}$. Since $\lim_{n\to\infty}\ell_n/n=1$ and $\lim_{n\to\infty}\ell_n=\infty$, we get
\[
 \frac1n\log\bigl(2^{-\alpha}\rho^{\alpha\ell_n}P_{\ell_n,\alpha}\bigr)
 =-\frac{\alpha\log2}{n}
  +\frac{\ell_n}{n}\Big(\alpha\log\rho
                +\frac{\log P_{\ell_n,\alpha}}{\ell_n}\Big), 
\]
which together with equation \eqref{eq:strong_proof_P_rate} implies $ \liminf_n \log S_{n,\alpha}/n \geq\alpha\log\rho-(\alpha-1)\renyi{\alpha}(\mu)$.
The upper bound \eqref{eq:upper_bnd_s_large_rho} gives the reverse
inequality for the limsup, thus \eqref{eq:brw_Sn_limit} holds almost surely. This completes the large-population $\log\rho>\renyi{\alpha}(\mu)$, for $\alpha>1$
for BRW.
\end{proof}

\section{The case $\alpha\in [0,1)$}\label{sec:alpha-01}

Fix $0<\alpha<1$ and let $\mu$ be a finitely supported probability measure
on $G$. The case $\alpha=0$ will be treated separately. In the
small-population regime, where $\log\rho\leq\renyi{1}(\mu)$, the result
follows directly from the monotonicity of Rényi entropy in its order $\alpha$.
For $\log\rho>\renyi{1}(\mu)$, we first explain why the argument used
for $\alpha>1$ does not extend to  $\alpha\in(0,1)$.
On the support $\{x\in G:\ \mu^{(n)}(x)>0\}$ of $\mu$ after $n$ steps of random walk, recall the notation
\[
 P_{n,\alpha}=\sum_x\mu^{(n)}(x)^\alpha,\qquad
 A_{n,\alpha}=\sum_xM_n(x)\mu^{(n)}(x)^{\alpha-1},\qquad
 S_{n,\alpha}=\sum_xM_n(x)^\alpha.
\]
All sums are finite since $\mu$ has finite support. For $\alpha>1$, equation \eqref{eq:upper_an-alpha}
gives $S_{n,\alpha}\geq A_{n,\alpha}^\alpha P_{n,\alpha}^{1-\alpha}$, thus $E_n=\{A_{n,\alpha}\geq\E A_{n,\alpha}/2\}$ forces the desired
lower bound in the proof with $\alpha>1$. For $0<\alpha<1$,
Jensen's inequality gives $S_{n,\alpha}\leq A_{n,\alpha}^\alpha
P_{n,\alpha}^{1-\alpha}$, which implies that a large $A_{n,\alpha}$ no longer forces the
required lower bound. For $\alpha\in(0,1)$, the success probability estimate fails since $\E [A^\alpha]\leq(\E A)^\alpha$ holds for every
nonnegative integrable $A$ and does not yield a uniform lower bound for
$\Prob(A\geq\E A/2)$. For example, if $A$ is $\varepsilon^{-1}$ with
probability $\varepsilon$ and is zero otherwise, then $\E [A]=1$,
$\E [A^\alpha]=\varepsilon^{1-\alpha}\leq1$, but
$\Prob(A\geq1/2)=\varepsilon\to0$. Independent subtrees can still yield events with probability bounded away from zero, but a suitable event must be first found by another argument.

\subsection{Log-likelihood function and large deviations} \label{sec:log-likelihood}

\textbf{The log-likelihood process.} Following \cite{golubeva2024asymptotic}, for the random walk $(Y_n)$ with step distribution $\mu$ on $G$, we define the \emph{log-likelihood process} by $L_n:=-\log \mu^{(n)}(Y_n)$, so the Shannon entropy of $Y_n$ is the expectation of $L_n$, that is $\E[L_n]=H_1(\mu^{(n)})$. We have
$\log \E[e^{tL_n}]=tH_{1-t}(\mu^{(n)})$. We define the logarithmic moment generating function $\Lambda_n: (-\infty,1]\to\mathbb R$ of $L_n$ and its limit by 
\begin{equation}\label{eq:lambda}
\Lambda_n(t):=\frac{1}{n}\log \E[e^{tL_n}],\qquad 
 \Lambda(t)=\lim_{n\to\infty}\Lambda_n(t).   
\end{equation}
So the asymptotic $\alpha$-R\'enyi entropy of the random walk $(G,\mu)$ captures the asymptotics of $\Lambda_n$. In particular, the $\alpha$-R\'enyi entropy of the random walk $(G,\mu)$ can be used in establishing large deviation bounds for $L_n/n$.
We investigate now properties of $\Lambda_n,\Lambda$, and upper/lower bounds for $L_n$ that can be deduced from the main results of \cite{golubeva2024asymptotic}. Theorem 1 of \cite{golubeva2024asymptotic} proves continuity and monotonicity of $\renyi{\alpha}$ for $\alpha<1$ and $\alpha>1$, with
continuity from below at $\alpha=1$. Their results do not establish differentiability
for every measure $\mu$. In Theorems 3 and 4 they establish analicity for two examples: the free group and the lamplighter group. In particular,
differentiability on $(-\infty,1)$ cannot hold in general, since 
a symmetric random walk on an amenable group with positive Shannon entropy has
$\renyi{1+}(\mu)=0<\renyi{1}(\mu)$, so we don't have differentiability of $\Lambda$ at $0$.

\textbf{The exponential change of measure.} 
A standard tool in large deviation theory is the \emph{exponential change
of measure}, also known as exponential tilting. The exponentially tilted measure $Q_{n,t}$ on the space of random walk trajectories of length $n$ is given by
\begin{equation}\label{eq:exp-measure-change}
\frac{dQ_{n,t}}{d\Prob}=e^{tL_n-n\Lambda_n(t)},
\end{equation}
$dQ_{n,t}=e^{tL_n}/\E[e^{tL_n}]d\Prob$. Under $Q_{n,t}$, the distribution of the endpoint $Y_n$ is
\[
Q_{n,t}(Y_n=x)
=
\frac{\mu^{(n)}(x)^{1-t}}
{\displaystyle\sum_{y\in\operatorname{supp}\mu^{(n)}}
\mu^{(n)}(y)^{1-t}},
\qquad x\in\operatorname{supp}\mu^{(n)}.
\]
Although the increments of the original walk are independent, they need
not remain so under the tilted measure. We denote expectation with
respect to $Q_{n,t}$ by $\E_{Q_{n,t}}$.

\textbf{Notation.}
For the finitely supported, nondegenerate distribution $\mu$ on $G$, set
$d=|\operatorname{supp}\mu|$, $p_*:=\min_{g\in\operatorname{supp}{\mu}}\mu(g)$, and $L=-\log p_*$.
We show existence and regularity  of $\Lambda$.
\begin{prop}\label{prop:properties_Lambda}
For $t\leq1$, the limit $\Lambda(t)=\lim_{n\to\infty}\Lambda_n(t)$ exists,
is finite, and equals $t \renyi{1-t}(\mu)$ for $t\ne0$, with $\Lambda(0)=0$.
It is convex, nondecreasing, and $L$-Lipschitz, and convergence is uniform
on compact subintervals of $(-\infty,1]$. Moreover for $0\leq t\leq 1$
\[
 0\leq\Lambda(t)\leq t\log d,\qquad
 \Lambda'_+(0)=\renyi{1}(\mu).
\]
and all one-sided  derivatives of $\Lambda$ lie in $[0,L]$ (only the left
derivative is considered at $1$).
\end{prop}
Remark that convexity ensures differentiability except at most countably many
points.
\begin{proof}
\textit{Existence of the limit.}
Equation \eqref{eq:limits_alpha_entr}
gives the existence of $\renyi{\alpha}$ for every $\alpha\geq 0$. We have 
\begin{equation}\label{eq:moment_generating_function_Ln}
 \E \big[e^{tL_n}\big]=\sum_{x\in\operatorname{supp}\mu^{(n)}}\mu^{(n)}(x)^{1-t},
\end{equation}
and for $t<1$, $t\ne0$, this gives $\Lambda_n(t)=tH_{1-t}(\mu^{(n)})/n$, and for $t=0$ is zero. For $t=1$ the sum is the support size, and so the pointwise limit follows, including $\Lambda(1)=\renyi{0}(\mu)$.

\textit{Regularity and uniform convergence.} The sites that can be reached in $n$ steps by the random walk $(Y_n)_n$ have probability at least $\mu^{(n)}(Y_n)>p_*^n$, thus $0\leq L_n\leq nL$.  By equation \eqref{eq:moment_generating_function_Ln} and finiteness of the support of $\mu$, the moment generating function $\Lambda_n$ is positive and differentiable for every $t\in \mathbb R$. For $t\leq1$, differentiating gives
\[
 \begin{aligned}
 \Lambda_n'(t)
 &=\frac{\E[L_ne^{tL_n}]}{n\E [e^{tL_n}]}=\frac{\E_{Q_{n,t}}[L_n]}{n},\\
\Lambda_n''(t)&=\frac1n\Big\{\frac{\E[L_n^2e^{tL_n}]}{\E [e^{tL_n}]}
     -\Big(\frac{\E[L_ne^{tL_n}]}{\E[ e^{tL_n}]}\Big)^2\Big\}
   =\frac{\operatorname{Var}_{Q_{n,t}}(L_n)}n.
 \end{aligned}
\]
Thus $0\leq\Lambda_n'(t)\leq L$ and $\Lambda_n''(t)\geq0$, since $\Lambda_n''(t)$ is the variance of $L_n$ under the tilted probability measure.  On $(-\infty,1]$ each $\Lambda_n$ is convex, nondecreasing and $L$-Lipschitz, and passing to pointwise limits gives 
the same properties for $\Lambda$. Let $A$ be a compact interval and, for $\delta>0$, choose a finite set $F_\delta\subseteq A$ such that every point of $A$ lies within distance
$\delta$ of some point of $F_\delta$. By the Lipschitz bounds for
$\Lambda_n$ and $\Lambda$, we obtain
\[
\sup_{t\in A}|\Lambda_n(t)-\Lambda(t)|
\leq
\max_{t\in F_\delta}|\Lambda_n(t)-\Lambda(t)|+2L\delta,
\]
and by taking $n\to\infty$ and then $\delta\downarrow0$, proves the uniform
convergence, including the case when $1\in A$.
The bound $0\leq\Lambda(t)\leq t\log d$ for $0\leq t\leq1$ follows from $0\leq \renyi{1-t}(\mu)\leq\log d$ together the values at zero and one and the fact that $\Lambda $ is nondecreasing.

\textit{The right derivative $ \Lambda'_+(0)$ at zero.}
$H_{\alpha}(\mu)$ is nonincreasing in $\alpha$, so passing to the limit preserves this property for $\renyi{\alpha}(\mu)$. The function
$\alpha\mapsto \renyi{\alpha}(\mu)$ is upper semicontinuous near one, being the
infimum of the continuous functions $H_\beta(\mu^{(n)})/n$.
Monotonicity gives $\lim_{\alpha\uparrow1}\renyi{\alpha}(\mu)\geq \renyi{1}(\mu)$,
and upper semicontinuity gives the reverse inequality, which together implies that the right derivative of $\Lambda$ at $0$ is $ \Lambda'_+(0)=\lim_{t\downarrow0}\Lambda(t)/t=\renyi{1}(\mu)$.

\textit{One-sided derivatives.}
The $L$-Lipschitz bound and monotonicity imply that every one-sided derivative of $\Lambda$ is
in $[0,L]$, and at each interior point these
derivatives exist by convexity. If $x<y$, then
$\Lambda'_+(x)\leq\Lambda'_-(y)$, so the nonempty open intervals
$(\Lambda'_-(x),\Lambda'_+(x))$ are pairwise disjoint. Assigning a
rational number to each such interval shows that there are at most
countably many nondifferentiability points.
\end{proof}

\textbf{Fenchel-Legendre transform of $\Lambda$}. The Fenchel--Legendre transform (or convex conjugate) of $\Lambda$,
restricted to $t\leq 1$, is defined by
\[
\Lambda^*(s):=\sup_{t\leq 1}\{ts-\Lambda(t)\}.
\]
Suppose that $\Lambda$ is differentiable at $t_0\in(0,1)$ and set
$s=\Lambda'(t_0)$. By convexity, $\Lambda(t)\geq\Lambda(t_0)+s(t-t_0)$ for $t\leq 1$, and 
consequently, $ts-\Lambda(t)\leq t_0s-\Lambda(t_0)$
with equality at $t=t_0$. Thus the supremum in the definition of
$\Lambda^*(s)$ is attained at $t_0$, and
\begin{equation}\label{eq:Fenchel-Legendre}
\Lambda^*(s)=t_0s-\Lambda(t_0).
\end{equation}
We prove first concentration estimates for $L_n/n$, by using differentiability points of $\Lambda$.
\begin{prop}\label{prop:renyi_ld_bounds}
For every $t_0\in(0,1)$ where $\Lambda$ is differentiable and for every $\delta>0$,
there are $c>0$ and $n_0$, such that for $n\geq n_0$ and $s=\Lambda'(t_0)$ 
\[
 Q_{n,t_0}\Big(\Big|\frac{L_n}{n}-s\Big|\geq \delta\Big)\leq2e^{-cn},
\]
which implies that under the original probability measure,
\begin{equation}\label{eq:concentration-ln}
 \lim_{\delta\downarrow0}\liminf_{n\to\infty}\frac1n
       \log\Prob\Big(\Big|\frac{L_n}{n}-s\Big|<\delta\Big)
 =\lim_{\delta\downarrow0}\limsup_{n\to\infty}\frac1n
       \log\Prob\Big(\Big|\frac{L_n}{n}-s\Big|<\delta\Big)
 =-\Lambda^*(s).
\end{equation}
\end{prop}
\begin{proof}
Fix a differentiability point $t_0\in(0,1)$ of $\Lambda$, set $s=\Lambda'(t_0)$,
and write $Q_n:=Q_{n,t_0}$ for this proof. We show that, under the measure $Q_n$, the derivative $s=\Lambda'(t_0)$ is a typical value for $L_n/n$. For every $v$ with $t_0+v\leq1$, the definition of $Q_n$ gives
\[
 \begin{aligned}
 \E_{Q_n}[e^{v(L_n-ns)}]&=\int e^{v(L_n-ns)}\,dQ_n
 =\int e^{v(L_n-ns)}\frac{dQ_n}{d\Prob}\,d\Prob
 =\E\!\Big[e^{v(L_n-ns)}e^{t_0L_n-n\Lambda_n(t_0)}\Big]\\
& =e^{-nvs-n\Lambda_n(t_0)}\E\big[e^{(t_0+v)L_n}\big]
 =\exp\!\big\{n[\Lambda_n(t_0+v)-\Lambda_n(t_0)-vs]\big\}.
 \end{aligned}
\]
 Taking logarithms and dividing by $n$ yields
\[
 \frac1n\log\E_{Q_n}[e^{v(L_n-ns)}] =\Lambda_n(t_0+v)-\Lambda_n(t_0)-vs.
\]
The limiting expression above has derivative zero at zero, and we use its left and right derivatives to bound the deviations of $L_n/n$ from $s$. Fix $\delta>0$. By differentiability of $\Lambda$ at $t_0$, we can choose $u>0$, with $t_0+u<1$, such that
\[
 \Lambda(t_0+u)-\Lambda(t_0)\leq u(s+\delta/2),\qquad
 \Lambda(t_0-u)-\Lambda(t_0)\leq-u(s-\delta/2).
\]
We use Markov's inequality for $L_n/n$ under the measure $Q_n$.  For the upper tail, by Markov's inequality applied to $e^{u(L_n-ns)}$ 
\[
 \begin{aligned}
 Q_n\Big(\frac{L_n}{n}\geq s+\delta\Big)&
 =Q_n\!\Big(e^{u(L_n-ns)}\geq e^{nu\delta}\Big)
 \leq e^{-nu\delta}\E_{Q_n}[e^{u(L_n-ns)}]\\
 &=e^{-nu\delta}e^{n\big(\Lambda_n(t_0+u)-\Lambda_n(t_0)-us\big)}
 =e^{n\big(\Lambda_n(t_0+u)-\Lambda_n(t_0)-u(s+\delta)\big)}.
 \end{aligned}
\]
For the lower tail, use $e^{-u(L_n-ns)}$. Since $u>0$, the event
$L_n-ns\leq-n\delta$ is equivalent to $-u(L_n-ns)\geq nu\delta$, therefore Markov's inequality with $v=-u$ gives
\[
 \begin{aligned}
  Q_n\Big(\frac{L_n}{n}\leq s-\delta\Big) & =Q_n\!\Big(e^{-u(L_n-ns)}\geq e^{nu\delta}\Big)
 \leq e^{-nu\delta}\E_{Q_n}[e^{-u(L_n-ns)}]\\
 &=e^{-nu\delta}
   e^{n\big(\Lambda_n(t_0-u)-\Lambda_n(t_0)+us\big)}
 =e^{n\big(\Lambda_n(t_0-u)-\Lambda_n(t_0)+u(s-\delta)\big)}.
 \end{aligned}
\]
By the choice of $u$, the limits of the two exponents divided by $n$ satisfy
\[
 \begin{aligned}
 \Lambda(t_0+u)-\Lambda(t_0)-u(s+\delta)
 &\leq u(s+\delta/2)-u(s+\delta)=-u\delta/2,\\
 \Lambda(t_0-u)-\Lambda(t_0)+u(s-\delta)
 &\leq-u(s-\delta/2)+u(s-\delta)=-u\delta/2,
 \end{aligned}
\]
and pointwise convergence of $\Lambda_n$ at $t_0,t_0-u,t_0+u$ makes both brackets at most
$-u\delta/4$ for all sufficiently large $n$.
Adding the two tail bounds yields
\[
  Q_{n}\Big(\Big|\frac{L_n}{n}-s\Big|\geq \delta\Big)
\leq  Q_n\Big(\frac{L_n}{n}\leq s-\delta\Big)+  Q_n\Big(\frac{L_n}{n}\geq s+\delta\Big)
 \leq2e^{-nu\delta/4}.
\]
For $U_{n,\delta}=\big\{\big|L_n/n-s\big|<\delta\big\}$, we have $Q_n(U_{n,\delta})\geq1-2e^{-nu\delta/4}$, hence
 \[
 \lim_{n\to\infty} \frac{1}{n}\log Q_n(U_{n,\delta})=0.
\]
Thsu every fixed neighbourhood of $s=\Lambda'(t_0)$ has $Q_n$ probability tending to one exponentially fast. For getting concentration bounds for $L_n/n$ under $\Prob$, we have
\[
 \begin{aligned}
 \Prob(U_{n,\delta}) &=\E[\mathbf1_{U_{n,\delta}}]=\E_{Q_n}\!\Big[\mathbf1_{U_{n,\delta}}\frac{d\Prob}{dQ_n}\Big]
 =\E_{Q_n}\!\Big[\mathbf1_{U_{n,\delta}}
       e^{-t_0L_n+n\Lambda_n(t_0)}\Big]\\
 &=e^{n\big(\Lambda_n(t_0)-t_0s\big)}
   \E_{Q_n}\!\Big[\mathbf1_{U_{n,\delta}}e^{-t_0(L_n-ns)}\Big].
 \end{aligned}
\]
On $U_{n,\delta}$ we have $|L_n-ns|<n\delta$, hence $e^{-nt_0\delta}\leq e^{-t_0(L_n-ns)}\leq e^{nt_0\delta}$, so multiplying this by the indicator of $U_{n,\delta}$ and taking $Q_n$-expectation yields 
\[
 e^{-nt_0\delta}Q_n(U_{n,\delta})
 \leq\E_{Q_n}\!\Big[\mathbf1_{U_{n,\delta}}e^{-t_0(L_n-ns)}\Big]
 \leq e^{nt_0\delta}Q_n(U_{n,\delta}),
\]
which together with the previous inequality implies
\[
 e^{n\big(\Lambda_n(t_0)-t_0s-t_0\delta\big)}Q_n(U_{n,\delta})
 \leq\Prob(U_{n,\delta})
 \leq e^{n\big(\Lambda_n(t_0)-t_0s+t_0\delta\big)}Q_n(U_{n,\delta}).
\]
For each fixed $\delta>0$, take lower and upper limits in $n$ in the inequalities above to obtain
\[
 \begin{split}
 \Lambda(t_0)-t_0s-t_0\delta
 &\leq\liminf_{n\to\infty} \frac{1}{n}\log\Prob(U_{n,\delta})\\
 &\leq\limsup_{n\to\infty} \frac{1}{n}\log\Prob(U_{n,\delta})
 \leq\Lambda(t_0)-t_0s+t_0\delta.
 \end{split}
\]
and then let $\delta\downarrow0$. The outer limits exist by monotonicity in $\delta$, and the displayed bounds are for $\delta\downarrow 0$ equal to $\Lambda(t_0)-t_0s=\Lambda^*(s)$, and this proves \eqref{eq:concentration-ln}.
\end{proof}

\textbf{Exponential moments and the threshold function in the entropy.}
For $0<\alpha<1$ and $\rho>1$, the competition between spatial spread
and population growth in the independent model is captured by
\[
\Theta_{n,\alpha}(\log\rho):=
\E\Big[e^{n(1-\alpha)\min\{L_n/n,\log\rho\}}\Big].
\]
To bound its logarithmic growth rate, note that for $x\in\mathbb R$ and
$0\leq t\leq 1-\alpha$, it holds $(1-\alpha)\min\{x,\log\rho\}
\leq tx+(1-\alpha-t)\log\rho,$
and therefore 
\[
 \Theta_{n,\alpha}(\log\rho)\leq e^{n(1-\alpha-t)\log\rho}\E \big[e^{tL_n}\big]
 =e^{n\big((1-\alpha-t)\log\rho+\Lambda_n(t)\big)}.
\]
Taking logarithms, dividing by $n(1-\alpha)$, passing to the upper
limit and choosing the optimal $t$ motivates the definition
\begin{equation}\label{eq:Psi_alpha}
\Psi_\alpha(\log\rho)=\log\rho-\frac1{1-\alpha}
 \sup_{0\leq t\leq1-\alpha}\{t\log\rho-\Lambda(t)\},
\end{equation}
while the continuity of $\Lambda$ ensures that the minimum is attained. 
The definition of $\Psi_\alpha$ involves subtracting a scaled version of
$\Lambda^*(\log\rho)$ from the population growth rate $\log\rho$.
Recall that $\Lambda^*$ is defined by taking the supremum over $t\leq 1$.
To relate it to the preceding bound, we therefore need to determine when
this supremum can be restricted to $[0,1-\alpha]$ without changing its
value. This depends on the one-sided derivatives of $\Lambda$.

\textbf{The threshold function $\Psi_\alpha$.}
For $\alpha\in(0,1)$, set $s_\alpha=\Lambda'_-(1-\alpha)$. By Proposition \ref{prop:properties_Lambda},
$\Lambda(0)=0$, $\Lambda'_+(0)=\renyi{1}(\mu)$ and
$\Lambda(1-\alpha)=(1-\alpha)\renyi{\alpha}(\mu)$, and $\Lambda$ is convex, which implies $s_\alpha=\Lambda'_-(1-\alpha)\geq \Lambda'_+(0)=\renyi{1}(\mu)$.
The function $t\mapsto t\log\rho-\Lambda(t)$ is concave, with
one-sided derivatives $\log\rho-\Lambda'_\pm(t)$, which determine
where the supremum in \eqref{eq:Psi_alpha} is attained.

\textit{Small population case.} If $\log\rho\leq \renyi{1}(\mu)$, then $\log\rho-\Lambda'_{+}(0)\leq 0$, which together with concavity  implies that the supremum in $\Psi_{\alpha}$ is attained at zero,
where the value of $\Psi_{\alpha}$ is zero, thus $ \Psi_\alpha(\log\rho)=\log\rho$.

\textit{Large population case.} If $\log\rho\geq s_\alpha$, then $\Lambda'_{-}(1-\alpha)\geq 0$, so the supremum is attained at $1-\alpha$, which gives
\[
 \Psi_\alpha(\log\rho)
 =\log\rho-\frac{(1-\alpha)\log\rho-\Lambda(1-\alpha)}{1-\alpha}
 =\renyi{\alpha}(\mu).
\]
\textit{Intermediate population case.} If $\renyi{1}(\mu)<\log\rho<s_\alpha$, then $\log \rho -\Lambda'_{+}(0)>0$ and $\log \rho - \Lambda'_{-}(1-\alpha)<0$, so the supremum $\sup_{0\leq t\leq1-\alpha}\{t\log\rho-\Lambda(t)\}$ cannot be attained at $0$ or at $1-\alpha$. Thus it has to be attained at some $t_0$ with $0<t_0<1-\alpha$. Suppose that the supremum is attained in $t_0\in(0,1-\alpha)$. At $t_0$, the left derivative of $t\mapsto t\log\rho-\Lambda(t)$ is nonnegative and the right derivative is nonpositive, that is $\log\rho-\Lambda'_-(t_0)\geq0$ and $\log\rho-\Lambda'_+(t_0)\leq0$, which implies $ \Lambda'_-(t_0)\leq\log\rho\leq\Lambda'_+(t_0)$.
We check that increasing the interval from $[0,1-\alpha]$ to $[0,1]$ cannot increase the supremum in $\Psi_\alpha$. Indeed, for $t>t_0$, by convexity $ (\Lambda(t)-\Lambda(t_0))/(t-t_0) \geq\Lambda'_+(t_0)\geq\log\rho$, and for  $t<t_0$, similarly
$(\Lambda(t)-\Lambda(t_0))/(t-t_0)\leq\Lambda'_-(t_0)\leq\log\rho$.
Multiplying by $t-t_0$ reverses the inequality in the second case, putting the two previous inequalities together, we obtain $ \Lambda(t)\geq\Lambda(t_0)+(t-t_0)\log\rho$ for $t\leq 1$; $t=1$ is also included by the continuity. Rearranging gives $ t\log\rho-\Lambda(t)  \leq t_0\log\rho-\Lambda(t_0)$ for every $t\leq 1$,
which shows that the same $t_0\in(0,1-\alpha)$ attains the
supremum for the full Fenchel--Legendre transform $\Lambda^*$. Thus in the intermediate population case, we have
\[
 \Psi_\alpha(\log\rho)=\log\rho- \frac{\Lambda^*(\log\rho)}{1-\alpha}.
\]
Combining the three cases, we obtain $\Psi_\alpha$ from \eqref{eq:psi_limit_function}
and if $s_\alpha=\Lambda'_-(1-\alpha)=\renyi{1}(\mu)$, the intermediate case is empty and the function agrees at the endpoints of the interval.

In order to handle both the independent random walks and branching random walks together, fix first some sequence $(c_n)_{n\in\N}$ with $\lim_{n}c_n=\log \rho$.
Proposition \ref{prop:properties_Lambda} and the description of $\Psi_{\alpha}$ gives the following bounds for $ \E[\exp\{n(1-\alpha)\min(L_n/n,\log\rho)\}]$.
\begin{prop}
Fix $0<\alpha<1$ and $\rho>1$. For any point $t_0\in(0,1-\alpha)$ at which
$\Lambda$ is differentiable, set $s=\Lambda'(t_0)$ (so $\Lambda^*(s)=t_0s-\Lambda(t_0)$).
For every finitely supported probability measure $\mu$ on $G$, we have
the upper bound
\begin{equation}\label{eq:exp-upper-bound}
 \limsup_{n\to\infty}\frac{1}{(1-\alpha)n}\log\Theta_{n,\alpha}(c_n)
 \leq\Psi_\alpha(\log\rho)\leq\min\{\log\rho,\renyi{\alpha}(\mu)\},
\end{equation}
and the lower bound
\begin{equation}\label{eq:exp-lower-bound}
 \liminf_{n\to\infty}\frac{1}{(1-\alpha)n}\log \Theta_{n,\alpha}(c_n)
 \geq\min\{s,\log\rho\}-\frac{\Lambda^*(s)}{1-\alpha}.
\end{equation}
\end{prop}
\begin{proof}
The inequality for the $\limsup$ has been proven in the discussion preceding the definition of $\Psi_{\alpha}$, so by choosing $t_0=0$ and $t_0=1-\alpha$ in the definition of $\Psi_{\alpha}$ yields the second inequality.
For the lower bound on $\liminf$, fix $ t_0\in(0,1-\alpha)$ and restrict to the event 
$U_{n,\delta}=\big\{|L_n/n-s\big|<\delta\big\}$, for some $\delta>0$. Since the map $x\mapsto\min\{x,c\}$ is 1-Lipschitz in each variable, we have $\min\{L_n/n,c_n\}\geq\min\{s,\log\rho\}-\delta-|c_n-\log\rho|$, and therefore
\begin{align*}
\Theta_{n,\alpha}(c_n)&\geq \E\!\Big[\mathbf1_{U_{n,\delta}}
e^{n(1-\alpha)\min\{L_n/n,c_n\}}\Big]\\
&\geq\E\!\Big[\mathbf1_{U_{n,\delta}}
e^{n(1-\alpha)\big(\min\{s,\log\rho\}-\delta-|c_n-\log\rho|\big)}\Big]\\
& =e^{n(1-\alpha)\big(\min(s_\theta,\log\rho)-\delta-|c_n-\log\rho|\big)}
\Prob(U_{n,\delta}).
\end{align*}
Taking logarithms and dividing by $n(1-\alpha)$ gives
\[
\frac{1}{n(1-\alpha)}\log\Theta_{n,\alpha}(c_n)
\geq\min\{s,\log\rho\}-\delta-|c_n-\log\rho|
       +\frac{\log\Prob(U_{n,\delta})}{n(1-\alpha)}.
\] 
Proposition~\ref{prop:renyi_ld_bounds}  ensures that $\Prob(U_{n,\delta})>0$ for all sufficiently large $n$. For fixed $\delta$, since $\lim_nc_n=\log\rho$, by taking the lower limit in the previous inequality, we get
\[
 \begin{aligned}
 \liminf_{n\to\infty}
 \frac{1}{n(1-\alpha)}\log\Theta_{n,\alpha}(c_n)
 \geq\min\{s,\log\rho\}-\delta
 +\frac1{1-\alpha}\liminf_{n\to\infty}
\frac1n\log\Prob(|L_n/n-c_n|<\delta).
 \end{aligned}
\]
Finally, letting $\delta\downarrow 0$ and using \eqref{eq:concentration-ln}, gives the lower bound for the $\liminf$.
\end{proof}


\subsection{Independent random walks for $\alpha\in(0,1)$}\label{sec:irw-alpha-small}

In this section, we prove Theorem~\ref{thm:main_independent},
part~\eqref{indep_small_alpha}. Fix $0<\alpha<1$ and define
\[
T_{n,\alpha}:=\sum_{x\in G}\min\bigl\{N_n\mu^{(n)}(x),
\bigl(N_n\mu^{(n)}(x)\bigr)^\alpha\bigr\}.
\]
This quantity arises naturally from the  distribution of $\widehat{\mathcal M}_n(x)$ which is binomial with parameters $N_n$ and $\mu^{(n)}(x)$. Indeed, Lemma~\ref{lem:binomial-bounds-alpha01}
shows that $T_{n,\alpha}$ controls the expected sum of the
$\alpha$-th powers of the occupation numbers. We first establish the
asymptotic growth rate of $T_{n,\alpha}$, which will be used to
determine the limiting Rényi entropy rate.
\begin{lemma}
We have, for $\alpha\in(0,1)$
 \begin{equation}\label{eq:occupancy_rate_formula}
 \lim_{n\to\infty}\bigg(\frac{H_\alpha(\Mi_n)}n-
 \frac{\log(N_n^{-\alpha}T_{n,\alpha})}{(1-\alpha)n}\bigg)=0,\quad \text{almost surely}.
\end{equation}
\end{lemma}
\begin{proof}
As before, let $\mathcal{S}_{n,\alpha}=\sum_x\mathcal{M}_n(x)^\alpha$.
Since $\alpha$ is fixed throughout the proof, we abbreviate this quantity
as $\mathcal{S}_n$.
The random variable $\mathcal M_n(x)\sim\operatorname{Bin}(N_n,\mu^{(n)}(x))$ has mean $N_n\mu^{(n)}(x)$, thus by Lemma \ref{lem:binomial-bounds-alpha01} and
linearity of the expectation we get
\begin{equation}\label{eq:En-Tn}
    c_{\alpha} T_{n,\alpha}\leq \E[\mathcal{S}_{n}]\leq T_{n,\alpha}
\end{equation}
For $i\in \{1,\ldots,N_n\}$, denote by $\mathcal{S}_n^{(-i)}$ the random variable obtained by removing from $\mathcal{S}_n$ the contribution of the $i$-th random walk, that is
\[
 \mathcal{S}_n^{(-i)}:=\sum_{x\in G}\Big(\sum_{j\ne i}\mathbf1_{\{X_{n,j}=x\}}\Big)^\alpha, 
\]
and write $\mathcal F_{-i}=\sigma(X_{n,j}:j\ne i)$ and $\mathcal F_i=\sigma(X_{n,1},\ldots,X_{n,i})$, with $\mathcal F_0$ being the trivial sigma-algebra, and set
$ D_i:=\E[\mathcal{S}_n\mid\mathcal F_i]-\E[\mathcal{S}_n\mid\mathcal F_{i-1}]$.
For $i<j$, $D_i$ is $\mathcal F_{j-1}$-measurable, so
$\E[D_iD_j]=\E\big[D_i\E[D_j\mid\mathcal F_{j-1}]\big]=0$.
Since $\mathcal{S}_n-\E [\mathcal{S}_n]=\sum_iD_i$, expanding the square gives
\begin{equation}\label{eq:var-Sn}
  \operatorname{Var}(\mathcal{S}_n)=\sum_{i=1}^{N_n}\E \big[D_i^2\big].   
\end{equation}
On the other hand, by independence of $X_{n,1},\ldots,X_{n,N_n}$, for every $i\in \{1,\ldots,N_n\}$
\[
 \E\!\big[\E[\mathcal{S}_n\mid\mathcal F_{-i}]\mid\mathcal F_i\big]
 =\E[\mathcal{S}_n\mid\mathcal F_{i-1}],
\]
which implies that $D_i=\E\big[\mathcal{S}_n-\E[\mathcal{S}_n\mid\mathcal F_{-i}]\mid\mathcal F_i\big]$.
Conditional Jensen's inequality together with the tower property yield
\[
 \E [D_i^2]
 \leq\E\!\Big[\E\!\big[
 (\mathcal{S}_n-\E[\mathcal{S}_n\mid\mathcal F_{-i}])^2\mid\mathcal F_i\big]\Big]
 =\E\!\Big[(\mathcal{S}_n-\E[\mathcal{S}_n\mid\mathcal F_{-i}])^2\Big]
 =\E[\operatorname{Var}(\mathcal{S}_n\mid\mathcal F_{-i})],
\]
and by summing over $i$ and using \eqref{eq:var-Sn} proves that
\begin{equation}\label{eq:Var-S_n-Sum}
\operatorname{Var}(\mathcal{S}_n)   \leq\sum_{i=1}^{N_n}\E\big[\operatorname{Var}(\mathcal{S}_n\mid\mathcal F_{-i})\big].
\end{equation}
We analyze the terms $\E[\operatorname{Var}(\mathcal{S}_n\mid\mathcal F_{-i})]$ separately. Since $\mathcal{S}_n^{(-i)}$ is $\mathcal F_{-i}$-measurable, writing 
\[
 \mathcal{S}_n-\mathcal{S}_n^{(-i)} =\bigl(\mathcal{S}_n-\E[\mathcal{S}_n\mid\mathcal F_{-i}]\bigr)
  +\bigl(\E[\mathcal{S}_n\mid\mathcal F_{-i}]-\mathcal{S}_n^{(-i)}\bigr),
\]
by squaring and conditioning on $\mathcal F_{-i}$ in the previous equation, the cross terms vanish, thus
\[
 \E\big[(\mathcal{S}_n-\mathcal{S}_n^{(-i)})^2\mid\mathcal F_{-i}\big]
 =\operatorname{Var}(\mathcal{S}_n\mid\mathcal F_{-i})
 +\bigl(\E[\mathcal{S}_n\mid\mathcal F_{-i}]-\mathcal{S}_n^{(-i)}\bigr)^2
 \geq\operatorname{Var}(\mathcal{S}_n\mid\mathcal F_{-i}).
\]
Taking expectations and using once again the tower property gives
 $\E[\operatorname{Var}(\mathcal{S}_n\mid\mathcal F_{-i})]\leq\E\big[(\mathcal{S}_n-\mathcal{S}_n^{(-i)})^2\big]$,
which together with \eqref{eq:Var-S_n-Sum} yields
\[
 \operatorname{Var}(\mathcal{S}_n)
 \leq\sum_{i=1}^{N_n}\E\big[\operatorname{Var}(\mathcal{S}_n\mid\mathcal F_{-i})\big]
 \leq\sum_{i=1}^{N_n}\E\big[(\mathcal{S}_n-\mathcal{S}_n^{(-i)})^2\big].
\]
If a vertex has $k$ particles, deleting one particle changes the sum $\mathcal{S}_{n}$ by $\Delta_k=k^{\alpha}-(k-1)^{\alpha}$ and $0\leq \Delta_k\leq 1$. Moreover, since $(1-1/k)^\alpha\geq1-1/k$, we get $k \Delta_k\leq k^\alpha$, and therefore
\[
\sum_{i=1}^{N_n}(\mathcal{S}_n-\mathcal{S}_n^{(-i)})^2 =\sum_{x\in\operatorname{supp}\mathcal M_n} \mathcal M_n(x)\Delta_{\mathcal M_n(x)}^2 \leq \mathcal{S}_n.
\]
Thus together with the previous inequality implies that 
$\operatorname{Var}(\mathcal{S}_n)\leq \E[\mathcal{S}_{n}]$.
Using $\operatorname{Var}(\mathcal{S}_n)\leq \E[\mathcal{S}_{n}]$ together with $\mathcal{S}_{n}\geq N_n^{\alpha}$, by  Chebyschev's inequality for 
$\varepsilon>0$ 
\[
\Prob\Big(\Big|\frac{\mathcal{S}_{n}}{\E [\mathcal{S}_{n}]}-1\Big|>\varepsilon\Big) \leq\frac1{\varepsilon^2\E [\mathcal{S}_{n}]} \leq\frac1{\varepsilon^2N_n^\alpha}.
\]
The right-hand side is summable, so  Borel--Cantelli gives $\lim_{n}\mathcal{S}_{n}/\E [\mathcal{S}_{n}]=1$ almost surely. Equation \eqref{eq:En-Tn} implies that $0<c_{\alpha}<\E[\mathcal{S}_{n}]/T_{n,\alpha}<1$, and since $\frac{\mathcal{S}_{n}}{T_{n,\alpha}}=\frac{\mathcal{S}_{n}}{\E[\mathcal{S}_{n}]}\cdot\frac{\E[\mathcal{S}_{n}]}{T_{n,\alpha}}$,
by taking logarithm and dividing through $n$, we obtain $\lim_{n\to\infty}n^{-1}\log\big(\mathcal{S}_{n}/T_{n,\alpha}\big)=0$ almost surely. This together with $H_{\alpha}(\Mi_n)=(\log \mathcal{S}_{n}-\alpha\log N_n)/(1-\alpha)$
yields \eqref{eq:occupancy_rate_formula}.
\end{proof}

\begin{proof}[Proof of Theorem \ref{thm:main_independent}\eqref{indep_small_alpha} for $\alpha \in (0,1)$]
We start with a basic observation. If $\log\rho\leq\renyi{1}(\mu)$, the
Shannon entropy of $\Mi_n$ attains the maximal asymptotic rate allowed
by the population size. The same conclusion follows for every smaller
$\alpha\in(0,1)$ from the elementary bounds
\begin{equation}\label{eq:inequality-entr}
H_1(\nu)\leq H_\alpha(\nu)\leq\log m,
\qquad \alpha\in(0,1),
\end{equation}
valid for any probability measure $\nu$ supported on at most $m$ points.
The first inequality follows from the monotonicity of Rényi entropy in  $\alpha$. The second follows from concavity, which yields $\sum_x\nu(x)^\alpha\leq m^{1-\alpha}$.
Taking logarithms and dividing by $1-\alpha$ gives the second inequality.

\textit{Small population case.} Assume $\log\rho\leq\renyi{1}(\mu)$. The empirical  measure $\Mi_n$ is supported on at most $N_n$ sites, so by \eqref{eq:inequality-entr}
\[
 \frac{H_1(\Mi_n)}n\leq\frac{H_\alpha(\Mi_n)}n
 \leq\frac{\log N_n}n\longrightarrow\log\rho,\qquad \text{as } n\to\infty.
\]
On any infinite countable group $G$, finite support of $\mu$ ensures the
finite exponential moment required by \cite[Theorem 2]{brieussel2026phasetransitionasymptoticentropy}, which gives
$\lim_{n\to\infty}H_1(\Mi_n)/n=\log\rho$ almost surely. Since both bounds above converge almost surely to the same limit $\log\rho$, the claim is proven.

\textit{Bounds for intermediate and large populations.} For both the intermediate and large population cases, we split $T_{n,\alpha}$ according to wether $N_n\mu^{(n)}$ is below or above one

\begin{equation}\label{eq:Tn_split}
 \begin{aligned}
 N_n^{-\alpha}T_{n,\alpha}
 &=N_n^{-\alpha}\sum_{\mu^{(n)}(x)<1/N_n}N_n\mu^{(n)}(x)
   +N_n^{-\alpha}\sum_{\mu^{(n)}(x)\geq1/N_n}
      N_n^\alpha\mu^{(n)}(x)^\alpha\\
 &=N_n^{1-\alpha}\sum_{\mu^{(n)}(x)<1/N_n}\mu^{(n)}(x)
   +\sum_{\mu^{(n)}(x)\geq1/N_n}\mu^{(n)}(x)^\alpha.
 \end{aligned}
\end{equation}
We identify these sums as expectations. On the support of $\mu^{(n)}$ we have
$ \mu^{(n)}(x)<1/N_n$ if and only if $ -\log\mu^{(n)}(x)>\log N_n$, thus the first sum is $N_n^{1-\alpha}\Prob(L_n>\log N_n)$. For the second sum, write
\[
 \sum_{\mu^{(n)}(x)\geq1/N_n}\mu^{(n)}(x)^\alpha
 =\sum_{\mu^{(n)}(x)\geq1/N_n}\mu^{(n)}(x)
   e^{-(1-\alpha)\log\mu^{(n)}(x)}
 =\E\!\big[e^{(1-\alpha)L_n}
        \mathbf1_{\{L_n\leq\log N_n\}}\big],
\]
so combining we get 
\begin{equation}\label{eq:split-expectation-minimum}
 \begin{aligned}
 N_n^{-\alpha}T_{n,\alpha}
 &=N_n^{1-\alpha}\Prob(L_n>\log N_n)
   +\E\!\big[e^{(1-\alpha)L_n}
        \mathbf1_{\{L_n\leq\log N_n\}}\big]\\
 &=\E\!\big[e^{(1-\alpha)\log N_n}\mathbf1_{\{L_n>\log N_n\}}
       +e^{(1-\alpha)L_n}\mathbf1_{\{L_n\leq\log N_n\}}\big]\\
 &=\E\big[e^{n(1-\alpha)\min\{L_n/n,\log N_n/n\}}\big].
 \end{aligned}
\end{equation}
Since $\lim_{n\to\infty}\log N_n/n=\log\rho$, the upper bound
\eqref{eq:exp-upper-bound} together with \eqref{eq:occupancy_rate_formula}
gives
\begin{equation}\label{eq:ind_upper}
   \limsup_{n\to\infty}\frac{ H_\alpha(\Mi_n)}{n}\leq\Psi_\alpha(\log\rho), 
\end{equation}
while \eqref {eq:exp-lower-bound} gives, for every
fixed differentiability point $t_0\in(0,1-\alpha)$ of $\Lambda$,
\begin{equation}\label{eq:ind_lower_derivative}
   \liminf_{n\to\infty}\frac{H_\alpha(\Mi_n)}n
 \geq\min\{\Lambda'(t_0),\log\rho\}
 -\frac{t_0\Lambda'(t_0)-\Lambda(t_0)}{1-\alpha}.  
\end{equation}
Letting $t_0\downarrow0$ gives 
\begin{equation}\label{eq:ind_lower}
 \liminf_{n\to\infty}\frac{H_\alpha(\Mi_n)}n
 \geq\min\{\renyi{1}(\mu),\log\rho\}.
\end{equation}
since $\lim_{t_0\to 0}t_0\Lambda'(t_0)-\Lambda(t_0)=0$ and $\lim_{t_0\to 0}\Lambda'(t_0)=\renyi{1}(\mu)$.

\textit{Intermediate population case.} Assume $\renyi{1}(\mu)<\log\rho\leq s_\alpha=\Lambda'_-(1-\alpha)$. The upper bound is given in \eqref{eq:ind_upper} by $\log\rho-\Lambda^*(\log\rho)/(1-\alpha)$. For the lower bound, choose a sequence $t_j\downarrow 0$, such that $\Lambda$ is differentiable in $t_j$. Since $\Lambda$ is convex, it holds $\lim_{j\to\infty}\Lambda'(t_j)=\Lambda'(0)=\renyi{1}(\mu)$, and by Proposition \ref{prop:properties_Lambda} we also have $0\leq \Lambda'(t_j)\leq L$ and $\lim_{j\to\infty}\Lambda (t_j)=\Lambda(0)=0$. This implies $\lim_j t_j \Lambda'(t_j)=0$ and $\lim_{j\to\infty}\min\{\Lambda'(t_j),\log \rho\}=\renyi{1}(\mu)$.
 Applying \eqref{eq:ind_lower} for each $j$ and then letting $j\to\infty$ proves
 \[
 \renyi{1}(\mu)\leq\liminf_{n\to\infty}\frac{H_\alpha(\Mi_n)}n
 \leq\limsup_{n\to\infty}\frac{H_\alpha(\Mi_n)}n
 \leq\Psi_\alpha(\log\rho),
\]
and this is the first inequality in the intermediate case, without assuming differentiability. For the matching  bounds under the differentiability condition, choose
$t_*\in(0,1-\alpha)$ such that either $\log\rho=\Lambda'_-(t_*)$ or $\log\rho=\Lambda'_+(t_*)$. Since $\Lambda$ is nondecreasing, for $t\leq 1$ it holds $t\log\rho -\Lambda(t)\leq t_*\log \rho-\Lambda (t_*)$, thus at $t_*$ the supremum over $t\in(0,1-\alpha)$ from \eqref{eq:Psi_alpha} is achieved. In particular
\[
 \Psi_\alpha(\log\rho)=\log\rho-\frac{t_*\log\rho-\Lambda(t_*)}{1-\alpha}=\log\rho-\frac{\Lambda^*(\log\rho)}{1-\alpha}.
\]
If $\Lambda$ is differentiable at $t_*$, then
$\Lambda'(t_*)=\log\rho$, and the lower bound in \eqref{eq:ind_lower}
can be applied directly with $t=t_*$ to obtain this lower bound, which matches the upper bound.
If $\Lambda$ is not differentiable at $t_*$, we need another proof idea. A finite convex function is differentiable except at at most countably
many points, and each point $t$ where $\Lambda$ is not differentiable gives a nonempty interval
$(\Lambda'_-(t),\Lambda'_+(t))$, and these intervals are disjoint for
distinct $t$. We can therefore choose differentiability points approaching
$t_*$ from the left or from the right, all within $(0,1-\alpha)$, and their
derivatives converge to the corresponding one-sided derivatives.
If $\log\rho=\Lambda'_-(t_*)$, choose $t_j\uparrow t_*$, such that $\Lambda$ is differentiable in $t_j$. Then
$\Lambda'(t_j)\leq\log\rho$ and $\lim_j\Lambda'(t_j)=\log\rho$, so
\eqref{eq:ind_lower} becomes
\[
 \liminf_{n\to\infty}\frac{H_\alpha(\Mi_n)}n
 \geq \Lambda'(t_j)-\frac{t_j\Lambda'(t_j)-\Lambda(t_j)}{1-\alpha}
 =\frac{(1-\alpha-t_j)\Lambda'(t_j)+\Lambda(t_j)}{1-\alpha},
\]
which together with the continuity of $\Lambda$ and convergence of $t_j$ to $t_*$ yields
\[
 \begin{aligned}
 \lim_{j\to\infty}
 \frac{(1-\alpha-t_j)\Lambda'(t_j)+\Lambda(t_j)}{1-\alpha}
 &=\frac{(1-\alpha-t_*)\log\rho+\Lambda(t_*)}{1-\alpha}\\
 &=\log\rho-\frac{t_*\log\rho-\Lambda(t_*)}{1-\alpha}
 =\Psi_\alpha(\log\rho),
 \end{aligned}
\]
thus the lower bound matches the upper bound.
If instead $\log\rho=\Lambda'_+(t_*)$, choose
$t_j\downarrow t_*$, such that $\Lambda$ is differentiable in $t_j$.  Now $ \Lambda'(t_j)\geq\log\rho$ and $ \lim_j\Lambda'(t_j)=\log\rho$, so the minimum in \eqref{eq:ind_lower} is $\log\rho$. Thus, for every $j$,
\[
 \liminf_{n\to\infty}\frac{H_\alpha(\Mi_n)}n
 \geq\log\rho-\frac{t_j \Lambda'(t_j)-\Lambda(t_j)}{1-\alpha},
\]
and since $\lim_j t_j\Lambda'(t_j)-\Lambda(t_j)=t_*\log\rho-\Lambda(t_*)$,
by taking $j\to\infty$ in the previous inequality, gives again the same matching lower bound
$\log\rho-(t_*\log\rho-\Lambda(t_*))(1-\alpha)=\Psi_\alpha(\log\rho)$. Combining with the upper bound yields
\[
 \Psi_\alpha(\log\rho) \leq\liminf_{n\to\infty}\frac{H_\alpha(\Mi_n)}n
 \leq\limsup_{n\to\infty}\frac{H_\alpha(\Mi_n)}n
 \leq\Psi_\alpha(\log\rho),
\]
and this proves the equality in the intermediate case.

\textit{Large population case.} Assume $\log\rho> s_{\alpha} = \Lambda'_-(1-\alpha)$. The upper bound follows from \eqref{eq:ind_upper}, since for $\log\rho> s_{\alpha}$, we have $\Psi_{\alpha}(\log \rho)=\renyi{\alpha}(\mu)$. For the matching lower bound, choose a sequence $(t_j)_j$ of points where $\Lambda$ is differentiable, such that $t_j\uparrow 1-\alpha$ and $0<t_j<1-\alpha$. The same convexity argument used in the intermediate case gives $0\leq \Lambda'(t_j)\leq \Lambda'_{-}(1-\alpha)=s_\alpha\leq \log \rho$ and $\lim_{j\to\infty}\Lambda'(t_j)=\Lambda'_{-}(1-\alpha)$, and in particular $\min\{\log \rho, \Lambda'(t_j)\}=\Lambda'(t_j)$ for every $j\in \N$. Substituting this into \eqref{eq:ind_lower_derivative}, we obtain
\[
 \begin{aligned}
 \liminf_{n\to\infty}\frac{H_\alpha(\Mi_n)}n
 \geq \Lambda'(t_j)-\frac{t_j\Lambda'(t_j)-\Lambda(t_j)}{1-\alpha}
 =\frac{(1-\alpha-t_j)\Lambda'(t_j)+\Lambda(t_j)}{1-\alpha}.
 \end{aligned}
\]
Since the derivatives of $\Lambda$ lie in $[0,L]$ by Proposition \ref{prop:properties_Lambda}, we first have $ 0\leq(1-\alpha-t_j)\Lambda'(t_j)
 \leq L(1-\alpha-t_j)\longrightarrow0$ as $j\to\infty$. Continuity at $t_j$ gives $\lim_{j\to\infty}\Lambda(t_j)=\Lambda(1-\alpha)=(1-\alpha)\renyi{\alpha}(\mu)$ again by Proposition \ref{prop:properties_Lambda}. Therefore, letting $j\to\infty$ in the preceeding lower bound yields 
 \[
 \liminf_{n\to\infty}\frac{H_\alpha(\Mi_n)}n
 \geq\frac{\Lambda(1-\alpha)}{1-\alpha}=\renyi{\alpha}(\mu),
\]
which together with the matching upper bound \eqref{eq:ind_upper} proves the claim in the large population case.
\end{proof}
In Section \ref{sec:alpha=0} the case $\alpha=0$ is considered.

\subsection{Entropic tubes}\label{sec:entropic-tubes}

We consider the set of typical branching particles in generation $n$ and
establish uniform control over their ancestral trajectories.

\textbf{Typical particles and entropic tubes.} We adapt the definitions of the entropic tube event and the set of typical particles from \cite{brieussel2026phasetransitionasymptoticentropy}.
In our notation, for $\delta,K>0$, these are defined as
\[
 \begin{aligned}
 \operatorname{Ent}^{1}_{n,\delta,K}
 &=\{|L_j-j\renyi{1}(\mu)|\leq j\delta+K\text{ for every }0\leq j\leq n\},\\
 \operatorname{Typ}^{1}_{n,\delta,K}
 &=\{v\in\GWT_n:|{-\log\mu^{(j)}(X_{v_j})}-j\renyi{1}(\mu)|
                  \leq j\delta+K\text{ for every }j\leq n\},
 \end{aligned}
\]
where $v_j$ is the ancestor of $v$ at generation $j$ and $L_0=0$, with $L_n=-\log \mu^{(n)}(Y_n)$. In \cite[Lemma 6]{brieussel2026phasetransitionasymptoticentropy} it is shown that the event $ \operatorname{Ent}^{1}_{n,\delta,K}$ has probability at least
$1-\varepsilon$, uniformly in $n$, after choosing $K$ sufficiently large
for fixed $\delta,\varepsilon>0$, and  \cite[Lemma 7]{brieussel2026phasetransitionasymptoticentropy} controls the fraction
of particles outside this tube.
We define a tube event for $\alpha\in(0,1)$ which will have the same role as the tube event from \cite{brieussel2026phasetransitionasymptoticentropy}, of controlling $\mu^{(n)}(Y_n)$ at time $n$, and also at splitting times of two ancestral lines. We look at deviations from $\Lambda'(t_0)$, rather than from $\Lambda'(0)$ as in the case of $\alpha=1$, for $t_0\in(0,1-\alpha)$ where $\Lambda$ is differentiable, and for the width of the tube we take some $w_n=o(n)$, uniform over $j\leq n $ rather than $j\delta+K$.
For $t_0\in(0,1-\alpha)$, write $s=\Lambda'(t_0)$ and recall the change of measure $dQ_{n,t_0}/d\Prob=e^{t_0 L_n-n\Lambda_n(t_0)}$ from \eqref{eq:exp-measure-change}.

For a deterministic function $w_n\geq0$, define the entropic tube event and the
corresponding set of \emph{typical particles at level $s$} by
\begin{equation}\label{eq:tube-typical-particles}
 \begin{aligned}
 \operatorname{Ent}_{n,t_0}
 &=\{|L_j-sj|\leq w_n\text{ for every }0\leq j\leq n\},\\
 \operatorname{Typ}_{n,t_0}
 &=\{v\in\GWT_n:|{-\log\mu^{(j)}(X_{v_j})}-sj|
                 \leq w_n\text{ for every }0\leq j\leq n\},
 \end{aligned}
\end{equation}
where $v_j$ is the ancestor of $v$ in the $j$-th generation.
Thus, the entropic tube event deals with the behavior of a single random walk, while the set of typical particles deals with branching particles whose ancestors fulfill the required  condition. We define the set of possible locations of $Y_n$ which fulfill $\operatorname{Ent}_{n,t_0}$ as
\[
B_n:=\{x\in\operatorname{supp}\mu^{(n)}:\ |{-\log\mu^{(n)}(x)}-ns|\leq w_n\}.
\]

\begin{prop}\label{lem:prob-typical-events}
Fix $t_0\in(0,1-\alpha)$ as above and set $s=\Lambda'(t_0)$.
There exist a deterministic sequence $w_n=o(n)$ such that under the tilted exponential measure $Q_{n,t_0}$ we have $\lim_{n\to\infty}Q_{n,t_0}(\operatorname{Ent}_{n,t_0})=1$.
Under the original probability measure $\Prob$, we have
\[
 \lim_{n\to\infty}\frac{1}{n}\log\Prob(\operatorname{Ent}_{n,t_0})=-\Lambda^*(s) \qquad  \text{and}\qquad 
\lim_{n\to\infty}\frac{1}{n}\Prob(Y_n\in B_n)=-\Lambda^*(s),
 \]
 which in turn implies that 
 \[
 \lim_{n\to\infty}\frac{1}{n}\log\frac{\Prob(Y_n\in B_n)}{\Prob(\operatorname{Ent}_{n,t_0})}=0.
 \]
\end{prop}
\begin{proof}
By the definition of convolution, we have $\mu^{(n)}(Y_n)\geq\mu^{(j)}(Y_j)\mu^{(n-j)}(Y_j^{-1}Y_n)$. Setting $L_{n-j}^{(j)}:=-\log\mu^{(n-j)}(Y_j^{-1}Y_n)$, by taking logarithms in the previous inequality we get $L_n\leq L_j+L_{n-j}^{(j)}$.
Under $\Prob$, $L_j$ and $L_{n-j}^{(j)}$ are independent, and
$L_{n-j}^{(j)}$ has the distribution of $L_{n-j}$.
The deviation of $k\Lambda_k$ from $k\Lambda$ is $o(n)$, for $0\leq k\leq n$. In order to see this, set $ e_n(t)=\max_{0\leq k\leq n}|k\Lambda_k(t)-k\Lambda(t)|$, for $t\in[0,1)$.
The convergence $\Lambda_k(t)\to\Lambda(t)$, as $k\to\infty$ implies
that for every $\eta>0$, we can choose $k_0$ so that
$|\Lambda_k(t)-\Lambda(t)|\leq\eta$ for every $k\geq k_0$. The finitely many $k$ with $0\leq k<k_0$ have a finite maximum $C$, so for $n\geq k_0$,
\[
 \begin{aligned}
 e_n(t)
 \leq\max\big\{C,\max_{k_0\leq k\leq n}
                       k|\Lambda_k(t)-\Lambda(t)|\big\}
 \leq\max\{C,\eta n\},\qquad
 \frac{e_n(t)}n\leq\max\{C/n,\eta\}.
 \end{aligned}
\]
By taking limit superior and then $\eta\downarrow 0$ proves that $e_n(t)=o(n)$.

Fix $\varepsilon>0$. Since $t_0\in(0,1-\alpha)$ is chosen so that $\Lambda$ is differentiable in $t_0$, there exists $u>0$ with
$0<t_0-u<t_0+u<1$ such that
\begin{equation}\label{eq:derivative-theta}
 \Lambda(t_0+u)-\Lambda(t_0)-u\Lambda'(t_0)<u\varepsilon/2,
 \qquad
 \Lambda(t_0-u)-\Lambda(t_0)+u\Lambda'(t_0)<u\varepsilon/2,   
\end{equation}
which together with $e_n(t)=o(n)$, implies that for any event $A$ determined by the first $j\leq n$
increments of the random walk on $G$, we have
\[
 Q_{n,t_0}(A)
 =\frac{\E[e^{t_0 L_n}\mathbf1_A]}{\E [e^{t_0 L_n}]}
 \leq\frac{\E[e^{t_0 L_j}\mathbf1_A]\,\E [e^{t_0 L_{n-j}}]}
                {\E [e^{t_0 L_n}]}.
\]
The event $\{L_j>sj+\varepsilon n\}$ is determined by the
first $j$ increments of $(Y_n)$, and under $\Prob$,
these increments are independent of the remaining $n-j$ increments.
Since $t_0>0$, and on $\{L_j>sj+\varepsilon n\}$, it holds $e^{t_0 L_j}\leq e^{-u(sj+\varepsilon n)}e^{(t_0+u)L_j}$,  path subadditivity $L_n\leq L_j+L_{n-j}^{(j)}$ therefore gives
\[
 Q_{n,t_0}(L_j>sj+\varepsilon n)
 \leq e^{-u(sj+\varepsilon n)}
 \frac{\E [e^{(t_0+u)L_j}]\,\E [e^{t_0 L_{n-j}}]}{\E [e^{t_0 L_n}]}.
\]
By the definition of $e_n(t)$, the two numerator factors and the
denominator above satisfy
\[
 \begin{aligned}
 \E [e^{(t_0+u)L_j}]
 &\leq\exp\{j\Lambda(t_0+u)+e_n(t_0+u)\},\\
 \E [e^{t_0 L_{n-j}}]
 &\leq\exp\{(n-j)\Lambda(t_0)+e_n(t_0)\},\\
 \E [e^{t_0 L_n}]
 &\geq\exp\{n\Lambda(t_0)-e_n(t_0)\},
 \end{aligned}
\]
and substituting back and using \eqref{eq:derivative-theta} and $j\leq n$ we finally obtain
\[
Q_{n,\theta}(L_j>sj+\varepsilon n)\leq \exp\bigl\{-u\varepsilon n/2+e_n(t_0+u)+2e_n(t_0)\bigr\}.
\]
Since $e_n(t_0+u)+2e_n(t_0)=o(n)$, the upper bound decays
exponentially, uniformly in $j\leq n$.

 For the lower tail, we use the same argument. On the event  $\{L_j\leq sj-\varepsilon n\}$, it holds $e^{t_0 L_j}=e^{(t_0-u)L_j}e^{uL_j}
 \leq e^{u(sj-\varepsilon n)}e^{(t_0-u)L_j}$, thus
\[
\begin{aligned}
 Q_{n,t_0}(L_j<sj-\varepsilon n) &
 \leq e^{u(sj-\varepsilon n)}
 \frac{\E [e^{(t_0-u)L_j}]\,\E [e^{t_0 L_{n-j}}]}{\E [e^{t_0 L_n}]}\\
 &\leq  \exp\bigl\{-u\varepsilon n/2+e_n(t_0-u)+2e_n(t_0)\bigr\},
 \end{aligned}
\]
where in the second inequality we have used the same idea as for the upper tail.
Thus the lower tail decays also exponentially, uniformly over $j\leq n$.
A union bound for the lower and upper tail yields
\[
 Q_{n,t_0}\bigl(\max_{0\leq j\leq n}|L_j-sj|>\varepsilon n\bigr)
 \leq2(n+1)\exp\{-u\varepsilon n/2+
       e_n(t_0+u)+e_n(t_0-u)+2e_n(t_0)\}\rightarrow
       0,
\]
and this proves concentration along the whole ancestral path, and not only at the endpoint.

\textit{The width of the entropic tube.} We seek for a deterministic sequence $w_n$ with $\lim_{n\to\infty} w_n/n=0$ and $\lim_{n\to\infty} Q_{n,t_0}\!\Big(\max_{0\leq j\leq n}|L_j-sj|\leq w_n\Big)=1$.
In the first part of the proof we have established concentration 
in a tube of width $\varepsilon n$ for every fixed $\varepsilon>0$, but this does not imply that we can replace $\varepsilon$ by any sequence tending to zero.
For each integer $k\geq2$, applying the first part of the proof for
$\varepsilon=1/k$, implies the existence of $a_k$ such that
\[
 Q_{n,t_0}\!\Big(\max_{0\leq j\leq n}|L_j-sj|>\frac nk\Big)
 \leq\frac1k
 \qquad\text{for every }n\geq a_k.
\]
Starting with $a_1=0$, enlarge the sequence $(a_k)_k$ recursively so that
$a_k>a_{k-1}$ and $a_k\geq k^2$. For $n\geq a_2$, define
\[
 k(n)=\max\{k\geq2:a_k\leq n\},\qquad w_n=\frac{n}{k(n)}.
\]

The set in the maximum is nonempty and finite, since
$a_k\geq k^2$ implies $k\leq\sqrt n$ whenever $a_k\leq n$. Moreover, $\lim_n k(n) =\infty$. 
Indeed, for any fixed $K\geq 2$, for any $n\geq a_K$ the index $K$ belongs to the set $\{k\geq 2: a_k\leq n\}$,
thus $k(n)\geq K$. Therefore $ \lim_{n\to\infty}w_n/n=\lim_{n\to\infty}1/k(n)=0$.
Using the width of the tube $w_n=n/k(n)$, we have
\[
 Q_{n,t_0}\!\Big(\max_{0\leq j\leq n}|L_j-sj|>w_n\Big)
 =Q_{n,t_0}\!\Big(\max_{0\leq j\leq n}|L_j-sj|> 
 \frac{n}{k(n)}\Big)\leq\frac1{k(n)}\rightarrow0, \qquad \text{as } n\to\infty,
\]
which implies that $ Q_{n,t_0}(\operatorname{Ent}_{n,t_0})
 \geq1-1/k(n)\rightarrow1$ as $n\to\infty$,
and therefore we obtain $\lim_{n\to\infty} n^{-1}\log Q_{n,t_0}(\operatorname{Ent}_{n,t_0})=0$. This proves the first claim.

Passing to the original walk probability measure we have
\[
\Prob(\operatorname{Ent}_{n,t_0})=\E_{Q_{n,t_0}}\!\big[
e^{-t_0 L_n}\E\big[e^{t_0 L_n}\big]\mathbf1_{\operatorname{Ent}_{n,t_0}}\big],
\]
and since on the tube event of width $w_n$, it holds $sn-w_n\leq L_n\leq sn+w_n$, we get
\[
 e^{-t_0(sn+w_n)}\E [e^{t_0 L_n}]Q_{n,t_0}(\operatorname{Ent}_{n,t_0})
 \leq\Prob(\operatorname{Ent}_{n,t_0})\leq e^{-t_0(sn-w_n)}\E [e^{t_0 L_n}]
Q_{n,t_0}(\operatorname{Ent}_{n,t_0}).
\]
Taking logarithms, dividing by $n$, and using equation \eqref{eq:Fenchel-Legendre} gives
\[
\lim_{n\to\infty}\frac{1}{n}\log\Prob(\operatorname{Ent}_{n,t_0})=-\Lambda^*(s)=\Lambda(t_0)-t_0 \Lambda'(t_0).
\]
The definition of the tube event implies $\operatorname{Ent}_{n,t_0} \subseteq \{Y_n \in B_n\}$, thus
\[
 \Prob(\operatorname{Ent}_{n,t_0})\leq \Prob(Y_n\in B_n)
 =\E [e^{t_0 L_n}]\,
   \E_{Q_{n,t_0}}[e^{-t_0 L_n}\mathbf1_{\{Y_n\in B_n\}}]
 \leq e^{-t_0(sn-w_n)}\E[e^{t_0 L_n}],
\]
and by taking logarithms and dividing by $n$ yields $\lim_{n\to\infty} n^{-1}\log \Prob(Y_n\in B_n)=-\Lambda^*(s)$,
and also $\lim_{n\to\infty}n^{-1}\log(\Prob(Y_n\in B_n)/\Prob(\operatorname{Ent}_{n,t_0}))=0$.
\end{proof}

Following \cite{brieussel2026phasetransitionasymptoticentropy}, we define the counting measure of typical particles in generation $n$ 
\begin{equation}\label{eq:typ-part}
M_n^{\rm typ}(x)=\sum_{v\in\operatorname{Typ}_{n,t_0}}\delta_{X_v},    
\end{equation}
and their cardinality
\[
 \widetilde N_n=\#\operatorname{Typ}_{n,t_0}=\sum_{x\in G}M_n^{\rm typ}(x).
\]
Similarly to \cite{brieussel2026phasetransitionasymptoticentropy}, we  upper bound the $L^2$-norm of $M_n^{\rm typ}$. Set $\widetilde C_n=\sum_{x\in G}M_n^{\rm typ}(x)^2$.
The random variables $M_n^{\rm typ}(x),\widetilde N_n,\widetilde C_n$ depend on $t_0$, but we suppress the dependence of $t_0$ for readability. Conditioning on the Galton-Watson tree $\GWT$, we have $ \Prob(v\in\operatorname{Typ}_{n,t_0}\mid\GWT)=\Prob(\operatorname{Ent}_{n,t_0})$. Thus
\[
\begin{aligned}
 \E[\widetilde N_n\mid\GWT]
 &=\E\!\big[\sum_{v\in\GWT_n}
       \mathbf1_{\{v\in\operatorname{Typ}_{n,t_0}\}}\ \mid \GWT\big]
 =\sum_{v\in\GWT_n}
       \E[\mathbf1_{\{v\in\operatorname{Typ}_{n,t_0}\}}\mid\GWT]\\
&=\sum_{v\in\GWT_n}\Prob(\operatorname{Ent}_{n,t_0})
 =Z_n\Prob(\operatorname{Ent}_{n,t_0}), 
 \end{aligned}
\]
and 
\[
 \E[\widetilde N_n]=\E\bigl[\E[\widetilde N_n\mid\GWT]\bigr]
 =\E[Z_n\Prob(\operatorname{Ent}_{n,t_0})]
 =\rho^n \Prob(\operatorname{Ent}_{n,t_0}).
\]
This together with Lemma \ref{lem:prob-typical-events} implies that the expected number of typical particles has exponential growth rate $\log\rho-\Lambda^*(s)$, not $\log\rho$.
In order to prove that branching particles are not too concentrated at a few sites, we upper bound  $\E[\widetilde C_n]$.
\begin{lemma}\label{lem:expectations}
Assume $\E[\xi^2]<\infty$, and set
$c=\E[\xi(\xi-1)]/\rho^2$. The following holds:
\begin{equation}\label{eq:l2norm-typ}
    \frac{\E[\widetilde N_n^2]}{(\E[\widetilde N_n])^2}
\leq\frac1{\rho^n\Prob(\operatorname{Ent}_{n,t_0})}
 +c\frac{\Prob(Y_n\in B_n)}{\Prob(\operatorname{Ent}_{n,t_0})}e^{w_n}
       \sum_{j=0}^{n-1}e^{(s-{\log\rho})j},
\end{equation}
and 
\begin{equation}\label{eq:collisions}
  \E[\widetilde C_n]\leq\rho^n\Prob(\operatorname{Ent}_{n,t_0})+
 c\rho^{2n}\Prob(\operatorname{Ent}_{n,t_0})e^{-ns+2w_n}\sum_{j=0}^{n-1}e^{(s-{\log\rho})j}.
\end{equation}
\end{lemma}
\begin{proof}
For the first moment of $\widetilde N_n$ we have 
$\E[\widetilde N_n] =\rho^n \Prob(\operatorname{Ent}_{n,t_0})$
and for the second moment, as in \cite[Lemma 8]{brieussel2026phasetransitionasymptoticentropy}, we split the pairs of typical particles according to their last common ancestor. Fix $0\leq j\leq n-1$. Throughout this proof,
$\Prob(\,\cdot\mid Y_0,\ldots,Y_j)$ denotes conditioning on the
$\sigma$-algebra generated by the first $j$ steps of the 
 random walk $(Y_n)_{n\in\N}$. If the path of the random walk has already violated the event
 $\operatorname{Ent}_{n,t_0}$ at some time $k\leq j$, then both
$\Prob(\operatorname{Ent}_{n,t_0}\mid Y_0,\ldots,Y_j)$ and
$\Prob(\operatorname{Ent}_{n,t_0},Y_n=x\mid Y_0,\ldots,Y_j)$
vanish. Otherwise the tube event condition at time $j$ implies $ \mu^{(j)}(Y_j)\geq e^{-sj-w_n}$. Since future increments $\eta_{j+1},\ldots,\eta_n$ are independent of the past and the entropic tube event implies $Y_n\in B_n$, we have
\begin{equation}\label{eqref:pb-entropic-up-bound}
\Prob(\operatorname{Ent}_{n,t_0}\mid Y_0,\ldots,Y_j)\leq\mu^{(n-j)}(Y_j^{-1}B_n),    
\end{equation}
and in particular for $x\in G$
\begin{equation}\label{eq:pb-entr-fixed-n}
  \Prob(\operatorname{Ent}_{n,t_0},Y_n=x\mid Y_0,\ldots,Y_j)\leq\mu^{(n-j)}(Y_j^{-1}x)   
\end{equation}
and this probability vanishes if $x\notin B_n$. We also have, for any $y\in \operatorname{supp}\mu^{(j)}$ that
\[
\Prob(Y_n\in B_n)=\sum_{z\in G}\mu^{(j)}(z)\mu^{(n-j)}(z^{-1}B_n)
 \geq\mu^{(j)}(y)\mu^{(n-j)}(y^{-1}B_n),
\]
and convolution yields $\mu^{(n)}(x)\geq\mu^{(j)}(y)\mu^{(n-j)}(y^{-1}x).$
On the random walk path of length $j$ that satisfies the entropic tube condition, taking $y=Y_j$, and using $\mu^{(n)}(x)\leq e^{-ns+w_n}$ on $B_n$, the previous inequality together with \eqref{eqref:pb-entropic-up-bound} yields
\[
 \Prob(\operatorname{Ent}_{n,t_0}\mid Y_0,\ldots,Y_j)\leq\Prob(Y_n\in B_n)e^{sj+w_n},
\]
and similarly, for $x\in B_n$
\[
\Prob(\operatorname{Ent}_{n,t_0},Y_n=x\mid Y_0,\ldots,Y_j)\leq e^{-ns+sj+2w_n}.
\]
The previous two upper bounds hold almost surely for all prefixes $\eta_1\cdots\eta_j$, because the conditional probabilities above vanish on finite prefixes that violate the entropic tube condition. Multiplying by the respective conditional probabilities, taking
expectations, and using the tower property we obtain
\begin{equation}\label{eq:upper-bnd-exp-tube}
\begin{aligned}
\E\!\big[\Prob(\operatorname{Ent}_{n,t_0}\mid Y_0,\ldots,Y_j)^2\big]
&\leq\Prob(Y_n\in B_n)e^{sj+w_n}
\E\!\big[\Prob(\operatorname{Ent}_{n,t_0}\mid Y_0,\ldots,Y_j)\big]\\
 &=\Prob(Y_n\in B_n)\Prob(\operatorname{Ent}_{n,t_0})e^{sj+w_n},
 \end{aligned}
\end{equation}
and similarly, for the event $\{\operatorname{Ent}_{n,t_0},Y_n=x\}$, summing over all $x\in G$
\begin{equation}\label{eq:upper-bnd-exp-tube-end}
 \begin{aligned}
 \sum_{x\in G}\E\!\big[\Prob(\operatorname{Ent}_{n,t_0},Y_n=x &\mid Y_0,\ldots,Y_j)^2\big]
 \leq e^{-ns+sj+2w_n}\sum_{x\in B_n}\E\!\big[\Prob(\operatorname{Ent}_{n,t_0},Y_n=x
 \mid Y_0,\ldots,Y_j)\big]\\
 &=e^{-ns+sj+2w_n}\sum_{x\in B_n}\Prob(\operatorname{Ent}_{n,t_0},Y_n=x)
=e^{-ns+sj+2w_n}\Prob(\operatorname{Ent}_{n,t_0}).
 \end{aligned}
\end{equation}
Similar to the genealogical decomposition in \cite[Section 4.1]{brieussel2026phasetransitionasymptoticentropy},  we have
\[
 \begin{aligned}
 \widetilde N_n^2 =\sum_{v,w\in\GWT_n}
       \mathbf1_{\{v,w\in\operatorname{Typ}_{n,t_0}\}}, \qquad
\widetilde C_n =\sum_{v,w\in\GWT_n}
       \mathbf1_{\{v,w\in\operatorname{Typ}_{n,t_0}\}}
       \mathbf1_{\{X_v=X_w\}}.
 \end{aligned}
\]
The diagonal pairs contribute $\widetilde N_n$ to both expressions. For distinct branching particles, let $|v\wedge w|=j$ denote the generation of
their last common ancestor. An ancestor at generation $j$ has
$\xi(\xi-1)$ ordered pairs of distinct children, while each particle at generation $j$ has an expected number of $\rho^{n-j-1}$ descendants at generation $n$, and the two descendant
trees are independent, thus
\[
 \E\big[\#\{(v,w)\in\GWT_n\times \GWT_n:v\ne w,\ |v\wedge w|=j\}\big]
 =\rho^j\E[\xi(\xi-1)]\rho^{2(n-j-1)}=c\rho^{2n-j}.
\]
Fix a realization of the genealogical tree $\GWT$ and two particles
$v,w\in\GWT_n$ with $|v\wedge w|=j$. Their ancestral positions agree
until time $j$, so $X_{v_k}=X_{w_k}$ for $0\leq k\leq j$. 
Given the tree and these shared positions, the two sets of edge
increments after time $j$ are independent and each consists of
independent $\mu$-distributed increments. Thus
\[
\Prob(v,w\in\operatorname{Typ}_{n,t_0}\mid\GWT,X_{v_0},\ldots,X_{v_j})
=\Prob(v\in\operatorname{Typ}_{n,t_0}\mid\GWT,X_{v_0},\ldots,X_{v_j})^2,
\]
and the tower property of the conditional expectation gives
\[
 \begin{aligned}
\Prob(v,w\in\operatorname{Typ}_{n,t_0}\mid\GWT)
 &=\E\!\big[\Prob(v\in\operatorname{Typ}_{n,t_0}
\mid\GWT,X_{v_0},\ldots,X_{v_j})^2\,\mid \,\GWT\big]\\
 &=\E\!\big[\Prob(\operatorname{Ent}_{n,t_0}\mid Y_0,\ldots,Y_j)^2\big]
 \end{aligned}
\]
where the last equality follows from the fact that, conditional on the tree,
$(X_{v_0},\ldots,X_{v_j})$ has the law of $(Y_0,\ldots,Y_j)$, and
for every possible value of this shared path, the conditional probability
of completing the path to a typical ancestral path equals the  
conditional probability of $\operatorname{Ent}_{n,t_0}$ given that
same path. The same argument can be applied for the random variable $\widetilde C_n$. Fixing $x\in G$, conditional independence after the splitting time at $x$ gives 
\[
\Prob(v,w\in\operatorname{Typ}_{n,t_0},X_v=X_w=x \mid\GWT,X_{v_0},\ldots,X_{v_j})=\Prob(v\in\operatorname{Typ}_{n,t_0},X_v=x\mid\GWT,X_{v_0},\ldots,X_{v_j})^2
\]
which with the tower property of the conditional expectation gives  
\[
 \Prob(v,w\in\operatorname{Typ}_{n,t_0},X_v=x,X_w=x\mid\GWT)
 =\E\!\big[
   \Prob(\operatorname{Ent}_{n,t_0},Y_n=x\mid Y_0,\ldots,Y_j)^2\big].
\]
Therefore,
\[
 \begin{aligned}
 \Prob(v,w\in\operatorname{Typ}_{n,t_0},X_v=X_w\mid\GWT)
 &=\sum_{x\in G}
    \Prob(v,w\in\operatorname{Typ}_{n,t_0},X_v=x,X_w=x\mid\GWT)\\
 &=\sum_{x\in G}\E\!\big[
    \Prob(\operatorname{Ent}_{n,t_0},Y_n=x\mid Y_0,\ldots,Y_j)^2\big].
 \end{aligned}
\]
Finally, the required expectations can be estimated as
\[
\begin{aligned}
E[\widetilde N_n^2]&=\rho^n\Prob(\operatorname{Ent}_{n,t_0})+c\sum_{j=0}^{n-1}\rho^{2n-j}
       \E\!\big[\Prob(\operatorname{Ent}_{n,t_0}\mid Y_0,\ldots,Y_j)^2\big]\\
       &\leq \rho^n\Prob(\operatorname{Ent}_{n,t_0})
    +c\rho^{2n}\Prob(Y_n\in B_n)\Prob(\operatorname{Ent}_{n,t_0})e^{w_n}
       \sum_{j=0}^{n-1}e^{(s-\log\rho)j},
\end{aligned}       
\]
where the inequality follows from equation \eqref{eq:upper-bnd-exp-tube}
together with $\rho^{-j}e^{sj}=e^{(s-\log\rho)j}$.  Dividing by
$(\E[\widetilde N_n])^2=\rho^{2n}\Prob(\operatorname{Ent}_{n,t_0})^2$, yields the first claim. For the second claim 
\[
 \begin{aligned}
 \E[\widetilde C_n]&=\rho^n\Prob(\operatorname{Ent}_{n,t_0})
+c\sum_{j=0}^{n-1}\rho^{2n-j}\sum_x\E\!\big[\Prob(\operatorname{Ent}_{n,t_0},Y_n=x
    \mid Y_0,\ldots,Y_j)^2\big]\\
    & \leq \rho^n\Prob(\operatorname{Ent}_{n,t_0})
+c\rho^{2n}\Prob(\operatorname{Ent}_{n,t_0})e^{-ns+2w_n}
       \sum_{j=0}^{n-1}e^{(s-\log\rho)j},
 \end{aligned}
\]
where in the inequality above we have used \eqref{eq:upper-bnd-exp-tube-end}.
\end{proof}


\subsection{Branching random walks for $\alpha\in(0,1)$} \label{sec:small_a_brw}

In this section, we prove part~\eqref{branching_small_alpha} of
Theorem~\ref{thm:main_branching} for $\alpha\in(0,1)$. Recall $S_{n,\alpha}=\sum_{x\in G}M_n(x)^\alpha$ and for this section set
\[
T_{n,\alpha}:=\sum_{x\in G}\min\bigl\{\rho^n\mu^{(n)}(x),(\rho^n\mu^{(n)}(x))^\alpha\bigr\}.
\]
We establish the upper and lower bounds separately and then combine them
to complete the proof of part~\eqref{branching_small_alpha} of
Theorem~\ref{thm:main_branching}.
\begin{prop}\label{prop:upper_bound-entropy}
If $\mu$ has finite support and $\E[\xi^2]<\infty$, then almost surely
\[
\limsup_{n\to\infty}\frac{H_\alpha(\overline M_n)}{n}\leq \Psi_\alpha(\log\rho),
\]
where $\Psi_\alpha$ is defined in \eqref{eq:Psi_alpha}.
\end{prop}
\begin{proof}
Since $M_n(x)^\alpha\leq M_n(x)$, and with concavity $\E [M_n(x)^\alpha]\leq(\rho^n\mu^{(n)}(x))^\alpha$, therefore $ \E [S_{n,\alpha}]\leq T_{n,\alpha}$.
By Markov's inequality $\Prob(S_{n,\alpha}\geq n^2T_{n,\alpha})\leq n^{-2}$ which combined with Borel-Cantelli yields $S_{n,\alpha}\leq n^2T_{n,\alpha}$, almost surely for $n$ large. On the other hand, since $Y_n\sim\mu^{(n)}$, by the same reasoning as in equation \eqref{eq:split-expectation-minimum}, the sum defining $T_{n,\alpha}$ satisfies
\[
 \rho^{-\alpha n}T_{n,\alpha} =\E\big[e^{n(1-\alpha)\min\{L_n/n,\log\rho\}}\big],
\]
and the logarithmic upper growth rate is bounded by $(1-\alpha)\Psi_\alpha(\log\rho)$ by  \eqref{eq:exp-upper-bound}. Using \eqref{eq:HM-small-alpha}
\[
 \begin{aligned}
 \limsup_{n\to\infty}\frac{H_\alpha(\overline M_n)}n
 \leq\limsup_{n\to\infty}\frac{\log\big(\rho^{\alpha n}\E\big[e^{n(1-\alpha)\min\{L_n/n,\log\rho\}}\big]\big)}{(1-\alpha)n}-\frac{\alpha}{1-\alpha}\log \rho
 \leq\Psi_\alpha(\log\rho).
 \end{aligned}
\]
\end{proof}
The upper bounds on the expected number of typical particles and on the
expected number of collisions yield a lower bound for the Rényi entropy
of order $\alpha\in(0,1)$ for BRW.

\begin{prop}\label{prop:lower-bnd-entr-01}
Suppose that $\mu$ has finite support and $\E[\xi^2]<\infty$.
Let $t_0\in(0,1-\alpha)$ be a point at which $\Lambda$ is differentiable,
and set $s=\Lambda'(t_0)$. If $\Lambda^*(s)<\log\rho$, then, writing
$d=(s-\log\rho)_+$, we have almost surely
\begin{equation}\label{eq:lower_bnd_liminf-HM}
    \liminf_{n\to\infty}\frac{H_\alpha(\overline M_n)}n \geq \frac1{1-\alpha}\Big(
 \frac{\log\rho}{\log\rho+d}
\big(\alpha\log\rho+(1-\alpha)s-\Lambda^*(s)-2(1-\alpha)d\big)
 -\alpha\log\rho\Big).
\end{equation}
In particular, if $s\leq\log\rho$,  we have $d=0$, and the bound is
$ \liminf_{n\to\infty}\frac{H_\alpha(\overline M_n)}n
 \geq s-\frac{\Lambda^*(s)}{1-\alpha}$.
\end{prop}
Before proving the result, we outline the main ideas. For
$s=\Lambda'(t_0)$, Lemma~\ref{lem:prob-typical-events} shows that the
expected number of typical particles with parameter $s$ grows at
exponential rate $\log\rho-\Lambda^*(s)>0$. 
This estimate alone does not control the spatial distribution of these particles, since branching may lead to a high concentration at single sites. Lemma~\ref{lem:expectations}
controls the second moment of the number
of typical particles and on the expected number of collisions.
Combining the Paley--Zygmund and Markov inequalities yields a positive
probability of having many typical particles with limited spatial
concentration. Hölder's inequality then converts these estimates into a
lower bound on $S_{n,\alpha}$. As in the case $\alpha>1$, we obtain an almost sure bound by waiting until the population is sufficiently large and applying the estimate to the
independent descendant subtrees. A single successful subtree suffices to
provide the desired lower bound on $S_{n,\alpha}$. The main difficulty
is to obtain a sufficiently strong lower bound on the success probability
of each subtree.

\begin{proof}[Proof of Proposition \ref{prop:lower-bnd-entr-01}]
Lemma~\ref{lem:prob-typical-events} and Lemma~\ref{lem:expectations} give
\[
\lim_{m\to\infty}\frac{1}{m}\log\Prob(\operatorname{Ent}_{m,t_0})=-\Lambda^*(s),\quad \lim_{m\to\infty}\frac{1}{m}\log\frac{\Prob(Y_m\in B_m)}{\Prob(\operatorname{Ent}_{m,\theta})}=0,\quad \lim_{m\to\infty}\frac{w(m)}{m}=0,
\]
and since  $d=(s-\log\rho)_+$, it holds $ \sum_{j=0}^{m-1}e^{(s-\log\rho)j}\leq m e^{dm}$. Thus the bounds for the expectations from Lemma~\ref{lem:expectations} can be written as 
\begin{equation}\label{eq:expectations-bounds-m}
\begin{aligned}
\lim_{m\to\infty}\frac{1}{m}\log\E[\widetilde N_m]=\log\rho-\Lambda^*(s),\quad
 \limsup_{m\to\infty}\frac{1}{m}\log\frac{\E[\widetilde N_m^2]}{(\E[\widetilde N_m])^2}\leq d,\\
 \quad
 \limsup_{m\to\infty}\frac{1}{m}\log\E[\widetilde C_m]\leq 2\log\rho-s-\Lambda^*(s)+d.
 \end{aligned}
\end{equation}
Hence, for fixed $\varepsilon>0$ and $m$ large,
it holds
$\log\E[\widetilde N_m]\geq m(\log\rho-\Lambda^*(s)-\varepsilon/2)$ and
$\log\E[\widetilde N_m^2]/\E[\widetilde N_m]^2\leq m(d+\varepsilon)$, and $\log\E[\widetilde C_m]\leq m(2\log\rho-s-\Lambda^*(s)+d+\varepsilon)$
for $m$ large. Since $m(\log\rho-\Lambda^*(s)-\varepsilon)\leq\log\E[\widetilde N_m]-\log2$, Paley--Zygmund applied to $\widetilde N_m$ yields
\[
 \Prob\big(\widetilde N_m\geq e^{m(\log\rho-\Lambda^*(s)-\varepsilon}\big)
 \geq\tfrac14 e^{-m(d+\varepsilon)},
\]
and Markov's inequality applied to $\widetilde C_m$ yields
\[
 \Prob\big(\widetilde C_m>e^{m (2\log\rho-s-\Lambda^*(s)+2d+4\varepsilon)}\big)
 \leq e^{-m(d+3\varepsilon)}.
\]
Subtracting the two bounds above shows that the intersection of $\big\{\widetilde N_m\geq e^{m (\log\rho-\Lambda^*(s)-\varepsilon)}\big\}$ and $ \big\{\widetilde C_m \leq e^{m (2\log\rho-s-\Lambda^*(s)+2d+4\varepsilon)}\big\}$ holds with probability at least $e^{-m(d+2\varepsilon)}
   (e^{m\varepsilon}/4-e^{-m\varepsilon})
 \geq e^{-m(d+2\varepsilon)}$ for $m$ large enough. Then 
 \[
 S_{m,\alpha}=\sum_{x\in G} M_m(x)^\alpha\geq\sum_{x\in G} M_m^{\rm typ}(x)^\alpha\geq \widetilde N_m^{\,2-\alpha}\widetilde C_m^{\,\alpha-1},
 \]
where the last inequality follows from Hölder's inequality with exponents $2-\alpha$ and $(2-\alpha)/(1-\alpha)$ which is $\sum_x(M_m^{\rm typ}(x))^\alpha\geq(\sum_x M_m^{\rm typ}(x))^{2-\alpha} (\sum_x(M_m^{\rm typ}(x))^2)^{\alpha-1}$.

On the event that there are enough particles but not too many collisions, i.e. on the event
$\{\log\widetilde N_m\geq m(\log\rho-\Lambda^*(s)-\varepsilon)\}
 \cap  \{\log\widetilde C_m\leq m(2\log\rho-s-\Lambda^*(s)+2d+4\varepsilon)\}$
which has probability at least $e^{-m(d+2\varepsilon)}$ for $m$ large, we have $\widetilde N_m>0$ and hence $\widetilde C_m>0$. By taking logarithms in the previous
inequality gives
\[
 \frac1m\log S_{m,\alpha}\geq(2-\alpha)\frac{\log\widetilde N_m}{m} -(1-\alpha)\frac{\log\widetilde C_m}{m},
\]
and by inserting the lower bound for $\widetilde N_m$ and the upper bound
for $\widetilde C_m$, yields 
\[
 \begin{aligned}
 \frac1m\log S_{m,\alpha}&\geq(2-\alpha)(\log\rho-\Lambda^*(s)-\varepsilon)
 -(1-\alpha)(2\log\rho-s-\Lambda^*(s)+2d+4\varepsilon)\\
 &=\alpha \log\rho+(1-\alpha)s-\Lambda^*(s)-2(1-\alpha)d-(6-5\alpha)\varepsilon:=C_{\varepsilon},
 \end{aligned}
\]
so $\log S_{m,\alpha}\geq mC_{\varepsilon}$. This is the first step of the proof.

We now proceed to finding a success probability along descendant subtrees, since the event described previously need not occur in a single tree at the root, and so we create many independent opportunities for it to occur. For a subtree rooted at $v\in\GWT_k$, a child $w\in\GWT_{k+m}$ is typical relative to $v$ if for all $0\leq j\leq m$ it holds $ |{-\log\mu^{(j)}(X_v^{-1}X_{w_{k+j}})}-sj|\leq w_m$, and
this is a fresh entropic tube starting at the identity, while the ancestral path before $v$ is not required to be typical.

We choose two sequences $(k_n)_n$ and $(m_n)_n$ both going to infinity such that $m_n+k_n=n$; we use the first $k_n$ generations to produce independent descendant trees, and the remaining $m_n=n-k_n$ generations to obtain the bound on $S_m$ determined above in one of these trees.  There are
$Z_{k_n}=\exp\{k_n\log\rho+o(k_n)\}$ such opportunities for the first $k_n$ generations, and the descendant subtrees of length $m_n$ have success probability at least
$e^{-(d+2\varepsilon)m_n}$, so we need $Z_{k_n}e^{-(d+2\varepsilon)m_n}$ to grow exponentially. Taking only $k_n\log\rho\approx(d+2\varepsilon)m_n$ would leave no
 linear margin to absorb the $o(n)$ error in the population
estimate, we therefore have to allow the additional error $\varepsilon m_n$
and impose, up to integer rounding, $k_n\log\rho=(d+3\varepsilon)m_n$ and $ k_n+m_n=n$
which by solving gives $ k_n=\Big\lceil\frac{d+3\varepsilon}{\log\rho+d+3\varepsilon}n\Big\rceil$
and $m_n=n-k_n$. Then $k_n,m_n\to\infty$ as $n\to\infty$ and
\[
 \frac{m_n}{n}\longrightarrow
 \frac{\log\rho}{\log\rho+d+3\varepsilon},\qquad
 k_n\log\rho-(d+2\varepsilon)m_n=\varepsilon m_n+O(1).
\]
Kesten--Stigum gives $\log Z_{k_n}=k_n\log\rho+o(k_n)$ almost surely, therefore
\[
 \log\bigl(Z_{k_n}e^{-(d+2\varepsilon)m_n}\bigr)
 =k_n\log\rho-(d+2\varepsilon)m_n+o(n)=\varepsilon m_n+o(n).
\]
Since $m_n/n$ tends to a positive number, the quantity inside the
logarithm grows exponentially and is eventually at least $n^2$. Conditionally on $\mathcal F_{k_n}$, the $Z_{k_n}$ descendant trees are
independent and each succeeds with probability at least
$e^{-(d+2\varepsilon)m_n}$ for all sufficiently large $n$.
For $v\in\GWT_{k_n}$, letting $E_{n,v}$ be the event that the descendant tree
rooted at $v$, observed for $m_n$ further generations is a success, we have $\Prob(E_{n,v}\mid\mathcal F_{k_n})\geq e^{-(d+2\varepsilon)m_n}$. The events $(E_v)_{v\in \GWT_{k_n}}$ are independent.
Let $F_n$ be the event that no descendant tree succeeds, so conditionally on
$\mathcal F_{k_n}$, $F_n=\bigcap_{v\in\GWT_{k_n}}E_{n,v}^{\,c}$, and thus
\[
 \begin{aligned}
 \Prob(F_n\mid\mathcal F_{k_n})
 &=\prod_{v\in\GWT_{k_n}}\bigl(1-\Prob(E_{n,v}\mid\mathcal F_{k_n})\bigr)
 \leq\prod_{v\in\GWT_{k_n}}\bigl(1-e^{-(d+2\varepsilon)m_n}\bigr)
 =\bigl(1-e^{-(d+2\varepsilon)m_n}\bigr)^{Z_{k_n}}\\
 &\leq\bigl(\exp\{-e^{-(d+2\varepsilon)m_n}\}\bigr)^{Z_{k_n}}
 =\exp\{-Z_{k_n}e^{-(d+2\varepsilon)m_n}\}.
 \end{aligned}
\]
The event $\{Z_{k_n}e^{-(d+2\varepsilon)m_n}\geq n^2\}$ is
$\mathcal F_{k_n}$-measurable, so taking expectations yields
\[
 \begin{aligned}
 \Prob\bigl(F_n\cap\{Z_{k_n}e^{-(d+2\varepsilon)m_n}\geq n^2\}\bigr)
 &=\E\big[\mathbf 1_{F_n}
       \mathbf 1_{\{Z_{k_n}e^{-(d+2\varepsilon)m_n}\geq n^2\}}\big]\\
 &=\E\big[\mathbf 1_{\{Z_{k_n}e^{-(d+2\varepsilon)m_n}\geq n^2\}}
       \Prob(F_n\mid\mathcal F_{k_n})\big]\\
       &\leq\E\big[
       \mathbf 1_{\{Z_{k_n}e^{-(d+2\varepsilon)m_n}\geq n^2\}}
       \exp\big\{-Z_{k_n}e^{-(d+2\varepsilon)m_n}\big\}\big]\\
       &=e^{-n^2}\Prob\bigl(Z_{k_n}e^{-(d+2\varepsilon)m_n}\geq n^2\bigr)\leq e^{-n^2}.
 \end{aligned}
\]
Since $\sum_n e^{-n^2}<\infty$, Borel--Cantelli implies that $F_n$ occurs only finitely
often, that is, a successful subtree exists for every sufficiently large $n$,
almost surely. Since $S_{n,\alpha}\geq e^{m_nC_\varepsilon}$
\[
 \liminf_{n\to\infty}\frac{\log S_{n,\alpha}}n
 \geq\frac{\log\rho}{\log\rho+d+3\varepsilon}
 \bigl(\alpha\log\rho+(1-\alpha)s-\Lambda^*(s)
       -2(1-\alpha)d-(6-5\alpha)\varepsilon\bigr),
\]
and by letting $\varepsilon\downarrow0$ we get
\begin{equation}\label{eq:liminf_rate}
 \liminf_{n\to\infty}\frac{\log S_{n,\alpha}}n
 \geq\frac{\log\rho}{\log\rho+d}
 \bigl(\alpha\log\rho+(1-\alpha)s-\Lambda^*(s)-2(1-\alpha)d\bigr).
\end{equation}
The factor $\log\rho/(\log\rho+d)$ is  the limiting
fraction of generations available to the successful descendant tree, and
for $d=0$, the fraction lost tends to zero as
$\varepsilon\downarrow0$.
Then in view of \eqref{eq:HM-small-alpha}, together with Kesten-Stigum and $1-\alpha>0$ the lower bound on the $\liminf$ follows.
\end{proof}

\begin{proof}[Proof of Theorem \ref{thm:main_branching} \eqref{branching_small_alpha} for $\alpha\in (0,1)$]\textit{Small population.} Assume $\log\rho\leq\renyi{1}(\mu)$. 
The finite support of $\mu$ and the assumption $\E[\xi^2]<\infty$ ensure
that the hypotheses of
\cite[Theorem 1]{brieussel2026phasetransitionasymptoticentropy} are satisfied.
Thus, if $\log\rho\leq\renyi{1}(\mu)$, we have almost surely $\lim_{n\to\infty} H_1(\overline M_n)/n=\log\rho$. Since $\overline M_n$ is supported on at most $Z_n$ sites,
\eqref{eq:inequality-entr} yields
\[
 \frac{H_1(\overline M_n)}n  \leq\frac{H_\alpha(\overline M_n)}n \leq\frac{\log Z_n}n.
\]
By Kesten--Stigum, the right-hand side converges almost surely to $\log\rho$ as $n\to\infty$, which together with the matching lower bound proves the claim for $\overline M_n$. Equation~\eqref{eq:normalization} together with $n^{-1}\log W_n\to0$ complete also the claim for $\M_n$.

\textit{Intermediate populations.} Assume $\renyi{1}(\mu)<\log\rho\leq s_{\alpha}=\Lambda'_-(1-\alpha)$.
Proposition \ref{prop:upper_bound-entropy} gives the claimed upper bound without any additional assumptions. To obtain the lower bound $\renyi{1}(\mu)$, choose a deterministic sequence of differentiability points $t_j\downarrow0$ in $(0,1-\alpha)$ and put $s_j=\Lambda'(t_j)$. Convexity and
$\Lambda'_+(0)=\renyi{1}(\mu)$ imply
\[
 s_j\rightarrow \renyi{1}(\mu)=\Lambda'_+(0),\qquad
 \Lambda^*(s_j)=t_js_j-\Lambda(t_j)\rightarrow0,\qquad \text{as } j\to\infty
\]
where the second limit uses continuity of $\Lambda$ at zero and
$\Lambda(0)=0$. Since $\renyi{1}(\mu)<\log\rho$, for $j$ large
we have $s_j<\log\rho$ and $\Lambda^*(s_j)<\log\rho$, thus Proposition \ref{prop:lower-bnd-entr-01} with $d=0$ yields
\[
 \liminf_{n\to\infty}\frac{H_\alpha(\overline M_n)}n \geq s_j-\frac{\Lambda^*(s_j)}{1-\alpha}
 \qquad\text{for every sufficiently large }j,
\]
and by letting $j\to\infty$ proves the claimed lower bound $ \liminf_n\frac{H_\alpha(\overline M_n)}n\geq \renyi{1}(\mu)$.

 For the matching lower and upper bounds under the differentiability condition, choose
$t_*\in(0,1-\alpha)$ such that either $\log\rho=\Lambda'_-(t_*)$ or $\log\rho=\Lambda'_+(t_*)$. Then $ \Lambda^*(\log\rho)=t_*\log\rho-\Lambda(t_*)$
 and $ \Psi_\alpha(\log\rho)=\log\rho-
\Lambda^*(\log\rho)/(1-\alpha)$. Choose differentiability points $t_j\to t_*$ from the side (left or right)
whose derivatives tend to $\log\rho$, and put $s_j=\Lambda'(t_j)$;
for details, see the proof of Theorem \ref{thm:main_independent}~\eqref{indep_small_alpha} for independent random walks in the intermediate regime.
Continuity of $\Lambda$ gives $\lim_j s_j=\log \rho$ and $\Lambda^*(s_j)=t_js_j-\Lambda(t_j) \to\Lambda^*(\log\rho)$.  Since $\Lambda(t_*)\geq0$ and $0<t_*<1-\alpha<1$, it also holds
$ \Lambda^*(\log\rho)\leq\theta_*\log\rho<\log\rho$, thus $\Lambda^*(s_j)<\log\rho$ for all sufficiently large $j$, and Proposition \ref{prop:lower-bnd-entr-01} applies again.
Setting $d_j=(s_j-\log\rho)_+\to0$, the expression for the lower bound tends to
\[
 \begin{aligned}
 &\frac1{1-\alpha}\Big(
 \frac{\log\rho}{\log\rho+d_j}
 \big(\alpha\log\rho+(1-\alpha)s_j-\Lambda^*(s_j)
      -2(1-\alpha)d_j\big)-\alpha\log\rho\Big)\\
 &\qquad\rightarrow
 \log\rho- \frac{\Lambda^*(\log\rho)}{1-\alpha}
 =\Psi_\alpha(\log\rho), \qquad \text{as } j\to\infty,
 \end{aligned}
\]
so $\Psi_{\alpha}$ is a matching lower bound under the differentiability condition.

\textit{Large populations.} Assume $\log\rho>s_{\alpha}=\Lambda'_-(1-\alpha)$. Choose a sequence $(t_j)_{j\in\N}$ of points where $\Lambda$ is differentiable, such that $t_j\uparrow 1-\alpha$ and $0<t_j<1-\alpha$, and write $s_j=\Lambda'(t_j)$. Convexity gives $0\leq \Lambda'(t_j)\leq \Lambda'_{-}(1-\alpha)=s_\alpha\leq \log \rho$ and $\lim_{j\to\infty}\Lambda'(t_j)=\Lambda'_{-}(1-\alpha)$. By Proposition \ref{prop:properties_Lambda}, we also have $\Lambda'(t_j)\leq L$. Since
\[
\Lambda^*(s_j)=t_js_j-\Lambda(t_j) \leq t_j\log\rho<(1-\alpha)\log\rho<\log\rho,
\]
Proposition \ref{prop:lower-bnd-entr-01} applies with $d=0$ and yields, for every $j$
\[
 \liminf_n\frac{H_\alpha(\overline M_n)}n
 \geq s_j-\frac{t_js_j-\Lambda(t_j)}{1-\alpha}
 =\frac{(1-\alpha-t_j)s_j+\Lambda(t_j)}{1-\alpha},
\]
and $0\leq(1-\alpha-t_j)s_j\leq L(1-\alpha-t_j)\to0$, and 
$\Lambda(t_j)\to\Lambda(1-\alpha)=(1-\alpha)\renyi{\alpha}(\mu)$ as $j\to\infty$. Letting $j\to\infty$ in the previous inequality, we obtain the lower bound $ \liminf_{n\to\infty}H_\alpha(\overline M_n)/n\geq \renyi{\alpha}(\mu)$. This together with Proposition \ref{prop:upper_bound-entropy} and with the definition $\Psi_{\alpha}$ from \eqref{eq:Psi_alpha}, implies that the upper bound for $\limsup_nH_\alpha(\overline M_n)/n$ is also $\renyi{\alpha}(\mu)$, thus matching the lower bound and this completes the proof of the large population regime. 
\end{proof}
The case $\alpha=0$ for branching random walks is established in Section \ref{sec:alpha=0}.


\subsection{The boundary case $\alpha=0$}\label{sec:alpha=0}

In this section, we treat the case $\alpha=0$ for independent and branching
random walks simultaneously, as the arguments are similar. The entropy of order zero is the logarithm of the number of occupied sites,
that is, the cardinality of the support of the empirical distribution.
Let $N_n$ independent random walks start at the identity $e\in G$ and
run for $n$ steps. Following the standard terminology for random walks,
we denote by $\mathcal R_n$ the number of sites occupied by these walks
at time $n$, and by $R_n$ the corresponding quantity for the branching
random walk. Thus,
\[
\mathcal R_n:=\bigl|\{x\in G:\mathcal M_n(x)>0\}\bigr|,
\qquad
R_n:=\bigl|\{x\in G:M_n(x)>0\}\bigr|.
\]
The $0$-Rényi entropies for the independent and branching random walks
are given by
\[
H_0(\Mi_n)=\log\mathcal R_n,
\qquad
H_0(\overline M_n)=H_0(\M_n)=\log R_n.
\]
The argument for $\alpha=0$ is similar to the case $0<\alpha<1$, with several
simplifications. Recall that
\[
\renyi{0}(\mu)=\lim_{n\to\infty}\frac{1}{n}\log|\operatorname{supp}\mu^{(n)}|=\Lambda(1),
\qquad s_0:=\Lambda'_-(1).
\]
The corresponding function $\Psi_0$ is given by
\begin{equation}\label{eq:Psi_zero}
\Psi_0(\log\rho)
= \log\rho-\sup_{0\leq t\leq 1}
\bigl\{t\log\rho-\Lambda(t)\bigr\}.
\end{equation}
The limit defining $\renyi{0}(\mu)$ exists by submultiplicativity of
$|\operatorname{supp}\mu^{(n)}|$. Since $\E[e^{L_n}]=|\operatorname{supp}\mu^{(n)}|$, we have
$\renyi{0}(\mu)=\Lambda(1)$. Finite support of $\mu$ ensures that
$s_0=\Lambda'_-(1)$ is finite. By convexity, the same three regime
analysis as for $0<\alpha<1$ yields $\Psi_0$ in the form
\eqref{eq:psi_limit_function}.
\begin{proof}[Proof of \Cref{thm:main_branching}\eqref{branching_small_alpha} and \Cref{thm:main_independent}\eqref{indep_small_alpha} for $\alpha=0$.]
The upper bound follows easily for all three regimes of $\rho$ in
both models. For independent random walks, Bernoulli's inequality yields
\[
\begin{aligned}
\E[\mathcal R_n]
&=\sum_{x\in G}\Prob(\mathcal M_n(x)>0)
=\sum_{x\in G}\bigl(1-(1-\mu^{(n)}(x))^{N_n}\bigr)\\
&\leq\sum_{x\in G}\min\{1,N_n\mu^{(n)}(x)\}
\leq\sum_{x\in G}\min\{1,\rho^n\mu^{(n)}(x)\}.
\end{aligned}
\]
For branching random walks, since $\E[M_n(x)]=\rho^n\mu^{(n)}(x)$, Markov's inequality give
\[
 \E [R_n]=\sum_{x\in G}\Prob(M_n(x)>0)\leq\sum_{x\in G}\min\{1,\E [M_n(x)]\}
 =\sum_{x\in G}\min\{1,\rho^n\mu^{(n)}(x)\}.
\]
For $a>0$ and $0\leq t\leq1$, it holds $\min\{1,a\}\leq a^{1-t}$, so 
summing only over the support of $\mu^{(n)}$ avoids any convention for $0^0$ at $t=1$. Thus
\[
 \E [R_n]\leq\rho^{n(1-t)}
       \sum_{x\in\operatorname{supp}\mu^{(n)}}\mu^{(n)}(x)^{1-t}
 =\rho^{n(1-t)}\E\big[e^{tL_n}\big]
 =\exp\Big\{n\big(\log\rho(1-t)+\Lambda_n(t)\big)\Big\},
\]
and exactly the same upper bound holds for $\E[\mathcal{R}_n]$. Fix $\varepsilon>0$ and $t\in [0,1]$. Since $\lim_n\Lambda_n(t)=\Lambda(t)$, Markov's inequality yields
\[
 \Prob\Big(R_n\geq e^{n\big((1-t)\log\rho+\Lambda(t)+\varepsilon\big)}\Big)
 \leq e^{-n\big((1-t)\log\rho+\Lambda(t)+\varepsilon\big)}\E [R_n]
 \quad\leq e^{-n\varepsilon/2},
\]
and similarly for $\mathcal{R}_n$
\[
 \Prob\Big(\mathcal R_n\geq e^{n\big((1-t)\log\rho+\Lambda(t)+\varepsilon\big)}\Big)
 \leq e^{-n\varepsilon/2}.
\]
The right-hand sides of the preceding two inequalities are summable for
each fixed $\varepsilon>0$. Applying the Borel--Cantelli lemma for $\varepsilon\downarrow0$ and a countable dense subset
of $[0,1]$, and using the continuity of $\Lambda$, we obtain almost surely
\[
\begin{aligned}
 \limsup_{n\to\infty}\frac{H_0(\Mi_n)}{n}=\limsup_{n\to\infty}\frac{\log \mathcal{R}_n}{n}&\leq\inf_{0\leq t\leq1}\{(1-t)\log\rho+\Lambda(t)\}
 =\Psi_0(\log\rho),\\
\limsup_{n\to\infty}\frac{H_0(\overline M_n)}{n}=\limsup_{n\to\infty}\frac{\log R_n}{n}&\leq\inf_{0\leq t\leq1}\{(1-t)\log\rho+\Lambda(t)\}
 =\Psi_0(\log\rho),
\end{aligned}
\]
thus the upper bounds are completed in all three regimes. For the matching lower bounds, we handle again the three cases separately.

\textit{Small populations.}
Assume $\log\rho\leq \renyi{1}(\mu)$. For independent random walks we have, by monotonicity in $\alpha$
\[
 H_1(\Mi_n)\leq H_0(\Mi_n)=\log\mathcal R_n\leq\log N_n.
\]
Dividing by $n$ and letting $n\to\infty$, the right-hand side converges to
$\log\rho$, while the left-hand side converges almost surely to $\log\rho$
by \cite[Theorem 2\textit{(i)}]{brieussel2026phasetransitionasymptoticentropy}.
Since $\Psi_0(\log\rho)=\log\rho$ whenever
$\log\rho\leq\renyi{1}(\mu)$, this proves the claim for independent random
walks in the small-population regime.

For branching random walks, we have
\[
H_1(\overline M_n)\leq H_0(\overline M_n)=\log R_n\leq\log Z_n.
\]
By \cite[Theorem 1\textit{(i)}]{brieussel2026phasetransitionasymptoticentropy},
in the regime $\log\rho\leq\renyi{1}(\mu)$, $\lim_nH_1(\overline M_n)/n=\log\rho$ almost surely.
Since $\lim_n\log Z_n/n=\log \rho$ almost surely, we get $\liminf_n H_0(\overline M_n)/n\geq \log\rho=\Psi_0(\log\rho)$.  Together with the matching upper bound, the proof for branching random walks in the small population regime is completed.

\textit{Intermediate populations.} 
Suppose that, for some $t_0\in(0,1)$, $\log\rho\in\{\Lambda'_-(t_0),\Lambda'_+(t_0)\}$, and
recall that $s_\alpha=\Lambda'_-(1-\alpha)\uparrow s_0:=\Lambda'_-(1)$
as $\alpha\downarrow0$. Assuming $\log\rho<s_0$, choose a deterministic
sequence $\alpha_j\downarrow0$ such that
$t_0<1-\alpha_j$ and $\log\rho<s_{\alpha_j}$ for every $j$.
By Theorem~\ref{thm:main_independent}~\eqref{indep_small_alpha}, the  equality in the intermediate regime yields,
simultaneously for all $j$, 
\[
 \lim_{n\to\infty}\frac{H_{\alpha_j}(\Mi_n)}n
 =\log\rho-\frac{\Lambda^*(\log\rho)}{1-\alpha_j},\qquad \text{almost surely}
\]
and by Theorem \ref{thm:main_branching}\eqref{branching_small_alpha} for branching random walks
\[
 \lim_{n\to\infty}\frac{H_{\alpha_j}(\overline M_n)}n
 =\log\rho-\frac{\Lambda^*(\log\rho)}{1-\alpha_j},\qquad \text{almost surely}.
\]
By monotonicity of Rényi entropy in $\alpha$,
\[
H_0(\Mi_n)\geq H_{\alpha_j}(\Mi_n),
\qquad
H_0(\overline M_n)\geq H_{\alpha_j}(\overline M_n).
\]
Combining these inequalities with the preceding limits and letting
$j\to\infty$ yields
\[
 \liminf_{n\to\infty}\frac{H_{0}(\Mi_n)}n
 \geq \lim_{j\to \infty}\log\rho-\frac{\Lambda^*(\log\rho)}{1-\alpha_j}=\Psi_0(\log \rho),\qquad \text{almost surely}
\]
\[
 \liminf_{n\to\infty}\frac{H_{0}(\overline M_n)}n
 \geq \lim_{j\to \infty} \log\rho-\frac{\Lambda^*(\log\rho)}{1-\alpha_j}=\Psi_0(\log \rho),\qquad \text{almost surely}.
\]
Together with the matching upper bounds, this establishes the claim for
both models in the intermediate regime

\textit{Large populations.}
Assume $\log\rho\geq s_0:=\Lambda'_-(1)$. By convexity,
$s_\alpha=\Lambda'_-(1-\alpha)\leq s_0$ for every $\alpha\in(0,1)$.
Hence, by Theorem~\ref{thm:main_independent},
~\eqref{indep_small_alpha}, and Theorem~\ref{thm:main_branching},
~\eqref{branching_small_alpha}, together with the monotonicity of
Rényi entropy, we obtain
\[
\liminf_{n\to\infty}\frac{H_0(\Mi_n)}{n}\geq\renyi{\alpha}(\mu),
\qquad
\liminf_{n\to\infty}\frac{H_0(\overline M_n)}{n}\geq\renyi{\alpha}(\mu)
\]
almost surely for each $\alpha\in(0,1)$. The claim follows by taking
$\alpha\downarrow0$ along a deterministic sequence and using the
right-continuity of $\alpha\mapsto\renyi{\alpha}(\mu)$ at $\alpha=0$,
as established in \cite{golubeva2024asymptotic}.
\end{proof}

\subsection{Examples}\label{sec:examples}

We now illustrate the results of Section~\ref{sec:alpha-01} for BRW on two classes of groups (the free group and the lamplighter group), for which explicit formulas for the $\alpha$-Rényi entropies of the random walk $(G,\mu)$ were obtained in \cite{golubeva2024asymptotic}. In both examples, the function $\Lambda$ is differentiable and strictly convex on $(0,1)$. Consequently, for every $0<\alpha<1$, the thresholds separating the three regimes in Theorems~\ref{thm:main_independent}\eqref{indep_small_alpha} and \ref{thm:main_branching}\eqref{branching_small_alpha} are distinct, and the corresponding upper and lower bounds for $H_0(\Mi_n)/n$ and $H_0(\overline M_n)/n$  match.

\subsubsection*{The free group $\mathbb F_d$}

Let $\mathbb F_d$ be the free group on $d\geq2$ generators, and let $\mu$ be the
uniform probability measure on the $2d$ generators and their inverses.  Write
$H(p)=-p\log p-(1-p)\log(1-p)$ for $0\leq p\leq 1$, set $q=2d-1$, and following the
notation of \cite[Section~3.1, equation~(3.3)]{golubeva2024asymptotic}, define for $p\in[1/2,1]$ the function
$f_\alpha(p)=\alpha\bigl(-\log(2d)+H(p)+p\log q\bigr)
 +(1-\alpha)(2p-1)\log q$ and
$p_\alpha^*=q^{2/\alpha-1}/(1+q^{2/\alpha-1})$. In \cite{golubeva2024asymptotic}, the authors obtain 
\[
 \renyi{\alpha}(\mu)=\frac{1}{1-\alpha}f_\alpha(p_\alpha^*),
 \qquad \alpha\in (0,2)\setminus \{1\},
\]
which together with the definition of $\Lambda$ gives $ \Lambda(t)=t h_{1-t}(\mu)=f_{1-t}(p_{1-t}^*)$, for $t\in(0,1)$. Thus $\Lambda$ is differentiable on $(0,1)$ and $\Lambda'(t)=\log(2d)-H(p_{1-t}^*) -(1-p_{1-t}^*)\log q$. In particular
\[
 \renyi{1}(\mu)=\Lambda'_+(0)
 =\frac{q-1}{q+1}\log q
\]
and for some $\alpha\in(0,1)$, $s_\alpha=\Lambda'_-(1-\alpha)
 =\log(2d)-H(p_\alpha^*) -(1-p_\alpha^*)\log q$. 
Differentiating $\Lambda'$, for $t\in(0,1)$, gives $ \Lambda''(t)>0$, thus $s_\alpha>\renyi{1}(\mu)$ for every $0<\alpha<1$. Since
$\renyi{1}(\mu)>0$, all three regimes in the definition of $\Psi_\alpha$ are nonempty as the growth
rate $\log\rho$ varies. In particular
for $\alpha\in(0,1)$ it holds, both for independent and branching random walks, under the assumptions Theorem \ref{thm:main_branching}\eqref{branching_small_alpha} and \ref{thm:main_independent}\eqref{indep_small_alpha} almost surely $ \lim_{n\to\infty} H_\alpha(\overline M_n)/n= \lim_{n\to\infty}H_\alpha(\Mi_n)/n= \Psi_\alpha(\log\rho)$, with $s_\alpha$ as computed above.

\subsubsection*{The lamplighter group}

Let $G=\mathbb Z_2\wr\mathbb Z$, and let $\mu$ be the switch--walk--switch
(SWS) random walk on $G$: at each step the lamp at the current position is switched with
probability $1/2$, the lamplighter makes one step of simple random walk
on $\mathbb Z$, and the lamp at the new position is switched with
probability $1/2$. By \cite[Theorem~3.5, equations~(3.8)--(3.9)]{golubeva2024asymptotic}, writing
\[
 \varphi_\alpha(p)=p\log2- \frac{\alpha}{2(1-\alpha)}
 \bigl((1-p)\log(1-p)+(1+p)\log(1+p)\bigr),
\]
with $p_\alpha^*=\frac{4^{1/\alpha}-4}{4^{1/\alpha}+4}$, it holds 
\[
 \renyi{\alpha}(\mu)=\varphi_\alpha(p_\alpha^*),\quad \text{for}\,\, 0<\alpha<1,
\qquad \text{and} \qquad
 \Lambda(t)=t\varphi_{1-t}(p_{1-t}^*),
 \quad \text{for}\,\, 0<t<1.
\]
By the definition of $\varphi_\alpha$, the function $\Lambda$ is differentiable on $(0,1)$, and it satisfies 
$\Lambda'_+(0)=\renyi{1}(\mu)=0$. On the other hand, for $\alpha\in(0,1)$,
\[
 s_\alpha=\Lambda'_-(1-\alpha) =p_\alpha^*\log2+
 \frac12\bigl((1-p_\alpha^*)\log(1-p_\alpha^*)
 +(1+p_\alpha^*)\log(1+p_\alpha^*)\bigr)>0.
\]
Since $\rho>1$, we have $\log\rho>0=\renyi{1}(\mu)$, thus the
small-population regime does not appear, and almost surely
\begin{equation*}\label{eq:Psi_lamplighter}
 \lim_{n\to\infty}\frac{H_\alpha(\overline M_n)}n= \lim_{n\to\infty}\frac{H_\alpha(\Mi_n)}{n}=  \Psi_\alpha(\log\rho)=
 \begin{cases}
  \displaystyle\log\rho-
    \frac{\Lambda^*(\log\rho)}{1-\alpha},
    &0<\log\rho<s_\alpha,\\[3mm]
  \renyi{\alpha}(\mu)=\varphi_\alpha(p_\alpha^*),
    &\log\rho\geq s_\alpha.
 \end{cases}
\end{equation*}


\section{Appendix} \label{sec:appendix}
\begin{lemma}[von Bahr--Esseen--Rosenthal inequality]\label{lem:independent_nonnegative_sum_moment}
For every $\alpha>1$ there exists $C_\alpha<\infty$ such that, for every
finite family of independent nonnegative random variables
$Y_1,\dots,Y_N$,
\[
\E\Big[\Big(\sum_{i=1}^NY_i\Big)^\alpha\Big] \leq C_\alpha\Big[ \Big(\sum_{i=1}^N\E[Y_i]\Big)^\alpha +\sum_{i=1}^N\E[Y_i^\alpha] \Big].
\]
\end{lemma}
\begin{proof}
The proof follows by applying the von Bahr--Esseen inequality \cite{vonBahrEsseen1965} when
$1<\alpha\leq2$ and Rosenthal's inequality \cite{Rosenthal1970} when $\alpha>2$ to the
centered variables $Y_i-\mathbb E[Y_i]$.
\end{proof}
\begin{lemma}\label{lem:binomial_moment}
For every $\alpha>1$, there is $C_\alpha<\infty$ such that, if
$Z\sim\operatorname{Bin}(N,p)$ and $\lambda=Np$, then 
$\E[Z^\alpha]\leq C_\alpha(\lambda+\lambda^\alpha)$.
\end{lemma}
\begin{proof}
Apply Lemma~\ref{lem:independent_nonnegative_sum_moment} to the independent
Bernoulli summands of $Z$, and use the fact that their expectations and their $\alpha$-moments both sum up to $\lambda$.
\end{proof}
\begin{lemma}\label{lem:binomial-bounds-alpha01}
If $B$ is binomial with mean $\lambda$, then for any $\alpha\in (0,1)$ there exist $c_{\alpha}>0$ with
\begin{equation}\label{eq:low_binomial_moment} 
c_\alpha\min\{\lambda,\lambda^\alpha\} \leq\E[B^\alpha] \leq\min\{\lambda,\lambda^\alpha\}.
\end{equation}
\end{lemma}
\begin{proof}
For the lower bound take $c_\alpha=\min\{1-e^{-1},2^{-\alpha}/8\}>0$, and for the upper bound,
use $B^\alpha\leq B$ for  $\alpha\in(0,1)$ and Jensen's inequality.  If $\lambda\leq1$, then
\[
\E[B^\alpha]\geq\Prob(B\geq1) \geq1-e^{-\lambda}\geq(1-e^{-1})\lambda.
\]
If $\lambda\geq1$, then $\E[B^2]\leq\lambda^2+\lambda\leq2\lambda^2$.
Paley--Zygmund therefore gives $\Prob(B\geq\lambda/2)\geq1/8$, and
hence $\E[B^\alpha]\geq2^{-\alpha}\lambda^\alpha/8$, and this proves the upper bound.
\end{proof}


\section{Questions and concluding remarks} \label{sec:questions}

An open question is whether there exists a nondegenerate, finitely
supported probability measure $\mu$ on a finitely generated group $G$
for which the convex function $t\mapsto t \renyi{1-t}(\mu)$ fails to be
differentiable at some $t_0\in(0,1)$.

\textbf{Removing the differentiability assumption.} 
Theorem~\ref{thm:main_branching} and Theorem~\ref{thm:main_independent} raise the question of whether the differentiability
assumption on $\Lambda$ can be removed. This assumption is needed
only to establish the matching lower bound in the intermediate regime.
The open case is that in which $\Lambda'_-(t_0)<\log\rho<\Lambda'_+(t_0)$
for some point $t_0\in(0,1-\alpha)$ at which $\Lambda$ is not differentiable.
We conjecture that the entropy rate still equals
$\Psi_\alpha(\log\rho)$ in this case, both for branching random walks
and for independent random walks. It would be interesting to determine whether the structure of the
underlying random walk allows one to overcome the obstruction caused
by the lack of differentiability.

\textbf{Differentiability of $\Lambda$.} 
A related question concerns the regularity of the limiting log
moment-generating function $\Lambda$. The identity $\Lambda(t)=t \renyi{1-t}(\mu)$, for $t\in(0,1)$
relates the differentiability of $\Lambda$ to the dependence of the
asymptotic Rényi entropy on its order. By convexity, $\Lambda$ is
differentiable except at most countably many points. It remains open
whether differentiability holds throughout $(0,1)$ for every finitely
supported probability measure $\mu$ on a countable group $G$.
More generally, one may ask which geometric or algebraic properties of
$G$, together with properties of $\mu$, ensure differentiability or even
analyticity of $\Lambda$. If $\Lambda$ is differentiable throughout
$(0,1)$, the results of Theorem~\ref{thm:main_branching} and Theorem~\ref{thm:main_independent} yield a complete description
of the asymptotic Rényi entropy rates without an additional
differentiability assumption.

\textbf{Second order asymptotics.}
Theorems~\ref{thm:main_branching} and~\ref{thm:main_independent} show that
branching and independent random walks have the same first order
asymptotics for their Rényi entropies. This agreement raises the question
of whether their second order asymptotics also agree.
More precisely, for $\alpha>1$, one may ask for the asymptotic behavior of $H_\alpha(\empirical_n)-n\min\{\log\rho,h_\alpha(\mu)\}$, and, for $0\leq\alpha<1$, of
$H_\alpha(\empirical_n)-n\Psi_\alpha(\log\rho)$.
Of particular interest are the order of these correction terms and the
existence of limiting distributions under suitable centering and rescaling.
Do the fluctuation scales differ between the various regimes, particularly
at the critical values separating them? More generally, at what scale does
the genealogical dependence between particles become apparent in the
Rényi entropy asymptotics of the branching random walk?

\textbf{Use of artificial intelligence.} The authors developed the main ideas of this work and directed
its mathematical development. Throughout the project, the authors used large language models
as research assistants: to explore specific questions arising in the proofs, to check some arguments
and the cited results. The authors take full responsibility for the mathematical content and presentation of the paper.

\textbf{Acknowledgments.}
This research was funded in part by the Austrian Science Fund (FWF) [10.55776/\allowbreak{}PAT3123425]. For open access purposes, the authors have applied a CC BY public copyright license to any author-accepted manuscript version arising from this submission.

\bibliographystyle{alpha}
\bibliography{lit_renyi_entropy}

\texttt{Nadia Fellin}, Universität Innsbruck, Austria. 
\texttt{Nadia.Fellin@uibk.ac.at}

\texttt{Martin Klötzer}, Universität Innsbruck, Austria. 
\texttt{Martin.Kloetzer@uibk.ac.at}

\texttt{Ecaterina Sava-Huss}, Universität Innsbruck, Austria.
\texttt{Ecaterina.Sava-Huss@uibk.ac.at}
\end{document}